\pdfoutput=1
\documentclass[11pt,reqno]{amsart}

\usepackage{amsmath,amsthm,amssymb,amsfonts}
\usepackage{enumerate}
\usepackage{tabto}
\usepackage[mathscr]{euscript}
\usepackage{xcolor}
\usepackage{layout}
\usepackage{fancyhdr}
\usepackage{array}
\usepackage{mathtools}
\usepackage{graphicx}
\usepackage{bm}
\usepackage{enumitem}
\usepackage{caption} 
\usepackage{color}
\usepackage{mathrsfs}
\usepackage{csquotes}
\usepackage{bookmark}
\usepackage{float}
\usepackage{multirow}
\usepackage[square,numbers,sort&compress]{natbib}
\usepackage{hyperref}
\hypersetup{colorlinks=true,linkcolor=blue,citecolor=red}
\allowdisplaybreaks
\usepackage{soul}
\usepackage{upgreek}

\def\Xint#1{\mathchoice
{\XXint\displaystyle\textstyle{#1}}%
{\XXint\textstyle\scriptstyle{#1}}%
{\XXint\scriptstyle\scriptscriptstyle{#1}}%
{\XXint\scriptscriptstyle\scriptscriptstyle{#1}}%
\!\int}
\def\XXint#1#2#3{{\setbox0=\hbox{$#1{#2#3}{\int}$ }
\vcenter{\hbox{$#2#3$ }}\kern-.6\wd0}}

\def\dashint{\Xint-}

\makeatletter
\renewcommand{\subsection}{%
  \@startsection{subsection}{2}{\z@}%
  {-3.25ex\@plus -1ex\@minus -.2ex}%
  {1.5ex\@plus .2ex}%
  {\normalfont\bfseries}}
\makeatother

\newtheorem{theorem}{Theorem}[section]
\newtheorem{lemma}[theorem]{Lemma}

\newtheorem{proposition}[theorem]{Proposition}

\newtheorem{remark}[theorem]{Remark}
\theoremstyle{definition}
\newtheorem{definition}[theorem]{Definition}
\numberwithin{equation}{section}

\newcommand{\Om}{\Omega}
\newcommand{\R}{\mathbb{R}}
\newcommand{\Psii}{\Psi}
\newcommand{\data}{\textnormal{\texttt{data}}}

\newcommand{\ve}{\varepsilon}

\newcommand{\al} {\alpha}

\newcommand{\la} {\lambda}

\newcommand{\noi} {\noindent}

\newcommand{\nonum} {\nonumber}

\begin{document}
\title[Calder\'on--Zygmund estimates for bounded minimizers]{Calder\'on--Zygmund estimates for bounded minimizers of generalized double phase variational integrals}

\author{Jehan Oh}\address{Department of Mathematics, Kyungpook National University, Daegu, 41566, Republic of Korea} \email{jehan.oh@knu.ac.kr}
\author{Ambesh Kumar Pandey}\address{Department of Applied Mathematics, Kongju National University, Gongju-si, Chungcheongnam-do, 32588, Republic of Korea} \email{pandey.ambesh190@gmail.com}

\thanks{This work is supported by the National Research Foundation of Korea (NRF) grant funded by the Korea government [Grant Nos. RS-2025-00555316 and RS-2025-25415411].}

\begin{abstract}
We consider bounded minimizers $u$ of variational integrals of generalized double phase type, whose energy density is given by $\Psi(x,t)=G(t)+a(x)H(t)$. Here $G$ and $H$ are Young functions, and the modulating coefficient $a(\cdot)\geq 0$ is H\"older continuous with exponent $\alpha\in(0,1]$. We prove local Calder\'on--Zygmund type estimates, from which it follows that $$\Psi(\cdot,|F|)\in L^{\Upsilon}_{\mathrm{loc}}\quad\Longrightarrow\quad\Psi(\cdot,|Du|)\in L^{\Upsilon}_{\mathrm{loc}}$$ for every Young function $\Upsilon$ in the same class as $G$ and $H$, provided that the datum $F$ satisfies a Morrey type decay condition and that $G$, $H$, and $\alpha$ are related by a dimension-free gap condition. In the model case $G(t)=t^{p}$ and $H(t)=t^{q}$ with $1<p\leq q$, the latter amounts to the bound $q\leq p+\alpha$. The proof is based on comparison estimates and on an exit time covering argument. Since $G$ and $H$ are not necessarily homogeneous, the comparison relies on an intrinsic rescaling and a harmonic type approximation lemma. In order to control the scaling parameter, we first derive the local H\"older continuity of $u$ from the decay condition on the datum.
\end{abstract}
\maketitle
\tableofcontents

\section{Introduction}\label{sec:setup}

In this paper, we establish local Calder\'on--Zygmund type estimates for bounded minimizers of nonhomogeneous variational integrals with the generalized double phase energy density
$$ \Psi(x,t):=G(t)+a(x)H(t), \qquad x\in\Om, \quad t\ge 0.$$
Here $\Om\subset\R^n$, $n\ge2$, is a bounded domain, $G,H$ are
Young functions and $0\le a\in C^{0,\alpha}(\Om)$ for some
$\alpha\in(0,1]$. Under a dimension-free gap condition on $G$ and $H$ and
a Morrey type decay assumption on the datum, we show that
$\Psii(\cdot,|Du|)$ inherits the local Orlicz integrability
of $\Psii(\cdot,|F|)$.

The choice $G(t)=t^p$, $H(t)=t^q$, with $1<p\le q$, leads
to the classical double phase integral
\[
 W^{1,1}(\Om)\ni v\longmapsto\int_\Om\bigl[|Dv|^p+a(x)|Dv|^q\bigr]\,dx.
\]
Such functionals were introduced by Zhikov in connection with homogenization and the Lavrentiev phenomenon \cite{Zhikov1986,Zhikov1995} and belong to the class of variational problems with $(p,q)$-growth studied by Marcellini \cite{Marcellini1991, Marcellini1989}. The coefficient $a(\cdot)$ determines two different phases of ellipticity. More precisely, the integrand exhibits $q$-growth for large gradients on the set $\{a(x)>0\}$, whereas on the zero set $\{a(x)=0\}$ it has $p$-growth.

For classical double phase functionals, the regularity of
local minimizers depends on the gap between $p$ and $q$ and
the H\"older regularity of the coefficient $a$. When
$a\in C^{0,\alpha}$, the standard gap condition is given by
\begin{equation}\label{standard_assmp}
    \frac{q}{p}\le 1+\frac{\alpha}{n}.
\end{equation}
Colombo and Mingione \cite{Colombo2015} proved local H\"older
continuity of the gradient when \eqref{standard_assmp} holds
with strict inequality. Baroni, Colombo, and Mingione
\cite{Baroni2018} covered the borderline case and treated a broader
class of double phase functionals. We refer to \cite{Baroni2015}
for Harnack inequalities for nonnegative minimizers.

For bounded minimizers, Colombo and Mingione \cite{Colombo2015a}
proved local H\"older continuity of the gradient under the
dimension-free condition
\begin{equation}\label{bdd_assmp}
   q\le p+\alpha.
\end{equation}
The bound \eqref{bdd_assmp} allows a wider range of $q$ than
\eqref{standard_assmp} when $p<n$, and the two bounds coincide
when $p=n$.

Colombo and Mingione \cite[Theorem~1.1]{Colombo2016} established
local Calder\'on--Zygmund estimates for distributional solutions
under the strict form of \eqref{standard_assmp}. De Filippis and
Mingione \cite{DeFilippis2019} extended these estimates to the
endpoint. For bounded minimizers, Colombo and Mingione
\cite[Theorem~1.2]{Colombo2016} obtained the corresponding
estimates under \eqref{bdd_assmp} when $p\le n$ and the datum
satisfies a Morrey type decay condition. Shin \cite{Shin2020}
also proved local Calder\'on--Zygmund estimates for bounded
distributional solutions of double phase equations with an
additional coefficient depending on the solution.

In the Orlicz setting, Baasandorj, Byun, and Lee
\cite{Baasandorj2021a} established global
Calder\'on--Zygmund estimates for bounded weak solutions
of quasilinear elliptic equations on nonsmooth domains.

Byun and Oh \cite{Byun2020} proved H\"older continuity and
Harnack inequalities for quasiminimizers of generalized
double phase functionals. Baasandorj, Byun, and Oh
\cite{Baasandorj2020} established Calder\'on--Zygmund
estimates for equations of generalized double phase type
under the growth condition
\[
\sup_{t>0}\frac{H(t)}{G(t)+G(t)^{1+\alpha/n}}<\infty.
\]
For $G(t)=t^p$ and $H(t)=t^q$, with $1<p\le q$,
this condition is equivalent to \eqref{standard_assmp}. Further extensions concern multi-phase problems, variable
exponents, matrix weights, and two modulating coefficients;
see \cite{Baasandorj2021,BaasandorjByunLee2022,Byun2026,ByunKim2026,OhPandey2026}.
Shin and Youn \cite{ShinYoun2025} and Chang \cite{Chang2026}
studied double phase equations with discontinuous coefficients.
For homogeneous Orlicz phase problems, Baasandorj and Byun
\cite{Baasandorj_2025} obtained regularity under suitable
growth conditions depending on additional assumptions on
the minimizer; see also \cite{Hasto2023}.

Motivated by \cite[Theorem~1.2]{Colombo2016}, we study
Calder\'on--Zygmund estimates for bounded minimizers
with generalized double phase growth. The main difficulties
arise from the lack of homogeneity of $G$ and $H$ and
the change of growth between the two phases. In particular,
the comparison estimates become delicate near the zero set
of $a(\cdot)$, where the energy does not directly control
the unweighted term $H(|Du|)$.

In the classical double phase case, a key ingredient in
treating the $p$-phase is the almost reverse H\"older
inequality in \cite[Lemma~6.4]{Colombo2016}. Its proof
relies on the fractional interpolation arguments presented
in \cite[Proposition~3.7]{Colombo2015a}, whose extension
to the general Orlicz setting is not immediate.
We therefore take a different approach based on intrinsic
rescaling and the harmonic type approximation of \cite{Baasandorj_2025}.

We assume $G,H\in\mathcal N$, where the class $\mathcal N$
and the indices $s(G)$ and $s(H)$ are defined in Subsection~\ref{subsec:musielak-orlicz}. As in \cite{Baasandorj_2025}, we impose the following gap condition for bounded minimizers with H\"older continuous coefficients
\begin{equation}\label{eq:113}
\lambda_2:=\sup_{t>0}\frac{t^\al}{1+t^\al}\cdot\frac{H(t^{-1})}{G(t^{-1})}<\infty. 
\end{equation}

We consider the generalized double phase functional
\begin{equation}\label{eq:Pfunctional}
W^{1,1}(\Om)\ni v\longmapsto
\mathcal P(v,\Om):=\int_\Om\Psii(x,|Dv|)\,dx.
\end{equation}
The vector field associated with $\mathcal P$ is given by
\begin{equation}\label{eq:Apsi}
A_\Psii(x,z):=D_z[\Psii(x,|z|)]
=\frac{G'(|z|)}{|z|}z
+a(x)\frac{H'(|z|)}{|z|}z,
\end{equation}
for $z\ne0$, with $A_\Psii(x,0):=0$.
Let $F:\Om\to\R^n$ be a measurable datum satisfying
$\Psii(\cdot,|F|)\in L^1(\Om)$, and let
$\mathcal G:\Om\times\R^n\to\R^n$ be a vector field such
that $\mathcal G(\cdot,F(\cdot))$ is measurable and
$\mathcal G(x,0)=0$ for a.e.~$x\in\Om$. We assume that
\begin{equation}\label{eq:Ggrowth}
|\mathcal G(x,z)|
\le L\frac{\Psii(x,|z|)}{|z|},
\qquad \text{for a.e.~}x\in\Om,\quad z\ne0,
\end{equation}
for some constant $L>0$.

We study bounded local minimizers of the functional
\begin{equation}\label{eq:functional}
\mathcal F(v,\Om):=
\int_\Om\Big[\Psii(x,|Dv|)
-\langle\mathcal G(x,F),Dv\rangle\Big]\,dx,
\end{equation}
defined for $v\in W^{1,1}(\Om)$ with
$\Psii(\cdot,|Dv|)\in L^1(\Om)$.
For open subsets $U\subset\Om$, we use the same notation
$\mathcal P(v,U)$ and $\mathcal F(v,U)$ by restricting
the integrals to $U$.

\begin{definition}\label{def:local-minimizer}
A function $u\in W^{1,\Psii}_{\mathrm{loc}}(\Om)$ is called
a local minimizer of $\mathcal F$ if
\[
\mathcal F(u,B)\le\mathcal F(u+\varphi,B)
\]
for every ball $B\Subset\Om$ and every
$\varphi\in W_0^{1,\Psii}(B)$.
The Musielak--Orlicz--Sobolev spaces are recalled in
Subsection~\ref{subsec:musielak-orlicz}.
\end{definition}

As in the classical bounded minimizer case, we impose a Morrey type decay condition on the datum. We assume that there exist $\kappa\in(0, 1)$ and $c_F\ge0$ such that
\begin{equation}\label{eq:127}
\dashint_{B_\varrho}\Psii(x,|F|)\,dx
\le c_F\,G(\varrho^{-\kappa})
\end{equation}
for every ball $B_\varrho\subset\Om$ with $\varrho\le1$.

The assumption on the datum is natural in the generalized Orlicz
setting. Indeed, for $G(t)=t^p$ and $H(t)=t^q$, \eqref{eq:127}
takes the form of the Morrey type decay condition in \cite[$(1.27)$]{Colombo2016},
with $p_0=p\kappa<p$. In the Orlicz case $a\equiv0$, a related Morrey type decay condition on the measure datum $\mu$, namely $\mu(B_\varrho)\le C\varrho^{n-\theta}G(\varrho^{\theta-1})$ with $\theta\in(0,1)$, appears in the local H\"older continuity theory for Orlicz equations with measure data in \cite[$(2.8)$ and Corollary~$2.12$]{ChlebickaGiannettiZatorskaGoldstein2024}.

We denote by $\data$ the following collection of parameters
\begin{align}\label{data}
\data \equiv \data\bigl(
\lambda_2,n,s(G),&s(H),\alpha,L,
[a]_{0,\alpha},\nonum\\
&\qquad\|a\|_{L^\infty(\Om)},
\|u\|_{L^\infty(\Om)},c_F,\kappa
\bigr).
\end{align}
We can now state the main result.
\begin{theorem}\label{thm:main}
Let $u\in W^{1,1}_{\mathrm{loc}}(\Omega)
\cap L^\infty(\Omega)$ be a local minimizer of $\mathcal F$ with
$$ \Psi(\cdot,|Du|),\ \Psi(\cdot,|F|)\in L^1(\Omega),$$
and suppose that \eqref{eq:113} and \eqref{eq:127} hold. Then, for every $\Upsilon\in\mathcal N$, we have
\begin{equation}\label{eq:cz-bounded-transfer}
\Psii(\cdot,|F|)\in L^\Upsilon_{\mathrm{loc}}(\Om)
\quad\Longrightarrow\quad
\Psii(\cdot,|Du|)\in L^\Upsilon_{\mathrm{loc}}(\Om).
\end{equation}
Moreover, if $\Psii(\cdot,|F|)\in L^\Upsilon_{\mathrm{loc}}(\Om)$,
then for every open set $\Om_0\Subset\Om$, there exist
$r\equiv r(\data,d,s(\Upsilon))\in(0,1]$ and
$c\equiv c(\data,d,s(\Upsilon))\ge1$, where
$d:=\operatorname{dist}(\Om_0,\partial\Om)$, such that
\begin{equation}\label{eq:cz-bounded-local}
\dashint_{B_{R/2}}\Upsilon(\Psii(x,|Du|))\,dx
\le
c\,\Upsilon\left(\dashint_{B_R}\Psii(x,|Du|)\,dx\right)
+c\dashint_{B_R}\Upsilon(\Psii(x,|F|))\,dx
\end{equation}
for every ball $B_R\subset\Om_0$ with $0<R\le r$.
\end{theorem}

For $G(t)=t^p$ and $H(t)=t^q$, with $1<p\le q$,
condition \eqref{eq:113} is equivalent to \eqref{bdd_assmp}.
The theorem also covers the logarithmic growth case
$G(t)=t^p$ and $H(t)=t^p\log(1+t)$ with $p>1$,
for which \eqref{eq:113} holds for every $\alpha\in(0,1]$.

We briefly outline the proof of Theorem~\ref{thm:main}.
We first establish local H\"older continuity of bounded
minimizers using the Morrey type decay condition on the datum.
Following \cite{Colombo2016,Baasandorj2020}, we consider
two successive comparison problems on the balls selected
by an exit time covering argument. The first is the
associated homogeneous Dirichlet problem, while the second
is obtained by fixing the coefficient at its minimum.

Since $G$ and $H$ are not necessarily homogeneous, the
second comparison requires a suitable rescaling.
We choose an intrinsic scaling parameter in terms of
the mean oscillation of the solution to the first comparison
problem, keeping the structural index bounds unchanged.
In the spirit of \cite{Hasto2023}, we use the local
H\"older estimate for $u$ in the comparison argument.
Together with the maximum principle, this estimate gives
a bound for the scaling parameter. This bound and the
gap condition \eqref{eq:113} allow us to apply the
harmonic type approximation lemma of
\cite[Lemma~6.1]{Baasandorj_2025}.

We distinguish two cases, the $G$-phase and the $(G,H)$-phase,
according to the size of $a(\cdot)$ on each comparison ball
(see \cite[Section~6]{Baroni2018}). In the former,
we use higher integrability and local gradient estimates,
while in the latter, the comparison is more direct.
Combining the comparison estimates with the Lipschitz bound
for the solution to the second comparison problem, we
obtain a level-set inequality. The desired result then
follows by integration and iteration.

The paper is organized as follows. Section~\ref{sec_prelim} contains the
preliminaries and the local H\"older continuity result.
Section~\ref{sec_comparison} is devoted to the covering argument and comparison
estimates. We prove Theorem~\ref{thm:main} in Section~\ref{Sec_main}.

\section{Preliminaries}\label{sec_prelim}

\noi We fix the notation and describe the function spaces associated with the
growth of the integrand. The auxiliary results needed in the proof of the main result
are collected in the last subsection.

\subsection{Notation}\label{subsec:notation}

Throughout, $\Omega$ is a bounded domain in $\mathbb R^n$, with $n\ge2$.
The symbols $|\cdot|$ and $\langle\cdot,\cdot\rangle$ denote the
Euclidean norm and inner product, respectively. The distributional
gradient of a function $v$ is denoted by $Dv$.

For $x_0\in\mathbb R^n$ and $r>0$, we denote the open ball of
radius $r$ centered at $x_0$ by
\[
 B_r(x_0):=\{x\in\mathbb R^n:|x-x_0|<r\}.
\]
We write $B_r$ when the center is clear from the context. The notation $U\Subset\Omega$ means that $\overline U$ is a compact
subset of $\Omega$.

We write $|E|$ for the Lebesgue measure of a measurable set $E$.
Whenever $0<|E|<\infty$ and $g\in L^1(E;\mathbb R^N)$, its average value
is denoted by
\[
 (g)_E:=\dashint_E g(x)\,dx
       :=\frac{1}{|E|}\int_E g(x)\,dx.
\]
For $\gamma\in(0,1]$, we use the H\"older seminorm
\[
 [g]_{0,\gamma;E}
 :=\sup_{\substack{x,y\in E\\x\ne y}}
       \frac{|g(x)-g(y)|}{|x-y|^\gamma}.
\]
When $E=\Omega$, the domain is omitted from this notation.

Throughout, $c$ and $C$ denote positive constants whose values may
change from line to line. A dependence on specified parameters is recorded
as $c\equiv c(\cdots)$, while constants that must retain their values are
distinguished by subscripts. For nonnegative quantities $X$ and $Y$,
we write $X\lesssim Y$ if $X\le cY$, and $X\approx Y$ if both
$X\lesssim Y$ and $Y\lesssim X$ hold. The dependence of the comparison
constants is understood from the relevant statement.

\subsection{Musielak--Orlicz--Sobolev spaces}
\label{subsec:musielak-orlicz}

We now briefly introduce Musielak--Orlicz spaces, also known as generalized
Orlicz spaces, which extend the classical Orlicz spaces. For detailed background, we refer to
\cite{Byun2020,harjulehto2019generalized,Musielak_1983}.

By a Young function we mean a convex, increasing function
$\Phi:[0,\infty)\to[0,\infty)$ such that $\Phi(0)=0$,
$\Phi(t)>0$ for $t>0$, and
\[
 \lim_{t\to0^+}\frac{\Phi(t)}{t}=0,
 \qquad
 \lim_{t\to\infty}\frac{\Phi(t)}{t}=\infty.
\]
We denote by $\mathcal N$ the subclass consisting of functions in
$C^1([0,\infty))\cap C^2((0,\infty))$ for which there is a constant
$s(\Phi)\ge1$ satisfying
\begin{equation}\label{eq:Phi-structure}
 \frac{1}{s(\Phi)}
 \le \frac{t\Phi''(t)}{\Phi'(t)}
 \le s(\Phi),
 \qquad t>0.
\end{equation}
We call the constant $s(\Phi)$ an index of $\Phi$. Integrating
\eqref{eq:Phi-structure} gives
\[
 1+\frac{1}{s(\Phi)}
 \le \frac{t\Phi'(t)}{\Phi(t)}
 \le 1+s(\Phi),
 \qquad t>0,
\]
and hence
\begin{equation}\label{eq:Phi-growth}
 \Phi(t)\approx t\Phi'(t)\approx t^2\Phi''(t),
 \qquad t>0,
\end{equation}
with comparison constants depending only on $s(\Phi)$.
The same bounds yield the scaling inequalities
\begin{equation}\label{eq:index}
 \begin{aligned}
 \lambda^{1+1/s(\Phi)}\Phi(t)
 &\le \Phi(\lambda t)
 \le \lambda^{1+s(\Phi)}\Phi(t)
 &&\text{if }\lambda\ge1,\\
 \lambda^{1+s(\Phi)}\Phi(t)
 &\le \Phi(\lambda t)
 \le \lambda^{1+1/s(\Phi)}\Phi(t)
 &&\text{if }0<\lambda\le1,
 \end{aligned}
\end{equation}
for every $t\ge0$; see also \cite{Byun2020,Baasandorj2020}.

We will also use the following version of Young's inequality, whose proof can be found in \cite[Lemma~3.5]{Baasandorj2020}. For every
$\Phi\in\mathcal N$, there exists $c\equiv c(s(\Phi))$ such that
\begin{equation}\label{eq:Young}
t\Phi'(s)+s\Phi'(t)\le\varepsilon\Phi(t)+\frac{c}{\varepsilon^{\,s(\Phi)}}\Phi(s),
\end{equation}
whenever $s,t\ge0$ and $0<\varepsilon\le1$.

For $\Phi\in\mathcal N$, we also introduce the auxiliary vector field
\begin{equation}\label{vector_field}
 V_\Phi(z):=
 \begin{cases}
 \displaystyle
 \left[\frac{\Phi'(|z|)}{|z|}\right]^{\frac12}\,z,&z\ne0,\\[10pt]
 0,&z=0.
 \end{cases}
\end{equation}
By the definition of $V_\Phi$ and \eqref{eq:Phi-growth}, we observe that
\[
  |V_\Phi(z)|^2\approx\Phi(|z|),
\]
with constants depending only on $s(\Phi)$. The vector field $A_\Psii$ defined in \eqref{eq:Apsi}
satisfies the following inequality
\begin{equation}\label{eq:monotone}
\begin{aligned}
&|V_G(z_1)-V_G(z_2)|^2
+a(x)|V_H(z_1)-V_H(z_2)|^2\\
&\qquad\le
c\langle A_\Psii(x,z_1)-A_\Psii(x,z_2),z_1-z_2\rangle
\end{aligned}
\end{equation}
for every $z_1,z_2\in\R^n$, where $c\equiv c(n,s(G),s(H))$.

By \eqref{eq:Phi-structure} and \eqref{eq:Phi-growth},
the vector field $A_\Psii$ defined in \eqref{eq:Apsi}
satisfies
\begin{equation}\label{eq:Astruct}
\begin{aligned}
|A_\Psii(x,z)|+|D_zA_\Psii(x,z)||z|
&\le c\frac{\Psii(x,|z|)}{|z|},\\
\frac1c\frac{\Psii(x,|z|)}{|z|^2}|\xi|^2
&\le\langle D_zA_\Psii(x,z)\xi,\xi\rangle,\\
|A_\Psii(x_1,z)-A_\Psii(x_2,z)|
&\le c|a(x_1)-a(x_2)|\frac{H(|z|)}{|z|},
\end{aligned}
\end{equation}
for every $x,x_1,x_2\in\Om$,
$z\in\R^n\setminus\{0\}$, and $\xi\in\R^n$,
where $c\ge1$ depends only on $n$, $s(G)$, and $s(H)$.

A density $\varphi:\Omega\times[0,\infty)\to[0,\infty)$ is called
a Musielak--Orlicz function if $\varphi(\cdot,t)$ is measurable for
each $t\ge0$, and $\varphi(x,\cdot)$ is a Young function for almost
every $x\in\Omega$. The conditions $\varphi\in\Delta_2$ and
$\varphi\in\nabla_2$ mean, respectively, that there exist constants
$K\ge2$ and $\ell>1$, independent of $x$ and $t$, such that
\begin{equation}\label{eq:prelim-doubling}
 \varphi(x,2t)\le K\varphi(x,t),
 \qquad
 \varphi(x,\ell t)\ge2\ell\,\varphi(x,t),
\end{equation}
for almost every $x\in\Omega$ and all $t\ge0$.
For a Young function $\Phi$, we use the same notation by setting
$\varphi(x,t)=\Phi(t)$. In particular, \eqref{eq:index}
implies that every $\Phi\in\mathcal N$ belongs to
$\Delta_2\cap\nabla_2$, with constants depending only on $s(\Phi)$.

The complementary density is defined pointwise by
\begin{equation}\label{eq:prelim-conjugate}
 \varphi^*(x,t)
 :=\sup_{\tau\ge0}\{t\tau-\varphi(x,\tau)\}.
\end{equation}
It satisfies $(\varphi^*)^*=\varphi$ and Young's inequality
\[
 st\le\varphi(x,s)+\varphi^*(x,t),
 \qquad s,t\ge0.
\]
Moreover, $\varphi\in\nabla_2$ if and only if
$\varphi^*\in\Delta_2$. If $\varphi(x,t)=\Phi(t)$ is independent of $x$, we denote its
complementary function by $\Phi^*(t)$.

The density relevant to the present problem is
\begin{equation}\label{eq:prelim-density}
 \Psi(x,t):=G(t)+a(x)H(t),
\end{equation}
where $G,H\in\mathcal N$ and $a\in C^{0,\alpha}(\Omega)$ is
nonnegative, with $\alpha\in(0,1]$. For almost every $x$, the function $\Psi(x,\cdot)$ belongs to
$\mathcal N$ with the common index
\[
 s_0:=\max\{s(G),s(H)\}.
\]
Consequently, $\Psi\in\Delta_2\cap\nabla_2$, with constants
depending only on $s(G)$ and $s(H)$.

The following normalization shows that the value $G(1)$ does not
enter our constants.

\begin{remark}\label{rem:normalization}
Let $\mu>0$. If we replace $G$, $H$, and $\mathcal G$ by $\mu G$, $\mu H$,
and $\mu\mathcal G$, then $\mathcal P$ and $\mathcal F$ are multiplied
by $\mu$. Hence the local minimizers do not change, and neither do
the indices $s(G)$ and $s(H)$ and the constants $\lambda_2$, $L$, and $c_F$ in
\eqref{eq:113}, \eqref{eq:Ggrowth}, and \eqref{eq:127}. Taking
$\mu=1/G(1)$, we may therefore assume that $G(1)=1$ in the proof of
any estimate that is invariant under this replacement. In this case,
\eqref{eq:113} with $t=1$ gives $H(1)\le2\lambda_2$.
\end{remark}

Let $\varphi$ be a Musielak--Orlicz function and let $N\ge1$.
The Musielak--Orlicz class $K^\varphi(\Omega;\mathbb R^N)$
consists of all measurable maps $v:\Omega\to\mathbb R^N$ such that
\[
 \int_\Omega \varphi(x,|v(x)|)\,dx<\infty.
\]
The associated Musielak--Orlicz space is
\begin{equation}\label{eq:prelim-orlicz-space}
 L^\varphi(\Omega;\mathbb R^N)
 :=\operatorname{span} K^\varphi(\Omega;\mathbb R^N).
\end{equation}
If $\varphi\in\Delta_2$, then
$L^\varphi(\Omega;\mathbb R^N)=K^\varphi(\Omega;\mathbb R^N)$.
The space $L^\varphi(\Omega;\mathbb R^N)$ is a Banach space with
respect to the Luxemburg norm
\begin{equation}\label{eq:prelim-luxemburg}
 \|v\|_{L^\varphi(\Omega;\mathbb R^N)}
 :=\inf\left\{\lambda>0:
 \int_\Omega\varphi\left(x,\frac{|v(x)|}{\lambda}\right)\,dx\le1
 \right\}.
\end{equation}

For the densities considered here, the Musielak--Orlicz--Sobolev
space is defined by
\begin{equation}\label{eq:prelim-sobolev-space}
 W^{1,\varphi}(\Omega;\mathbb R^N)
 :=\bigl\{v\in L^\varphi(\Omega;\mathbb R^N):
 Dv\in L^\varphi(\Omega;\mathbb R^{N\times n})\bigr\},
\end{equation}
where $Dv$ denotes the distributional gradient. We equip this space
with the norm
\[
 \|v\|_{W^{1,\varphi}(\Omega;\mathbb R^N)}
 :=\|v\|_{L^\varphi(\Omega;\mathbb R^N)}
   +\|Dv\|_{L^\varphi(\Omega;\mathbb R^{N\times n})}.
\]
We define $W^{1,\varphi}_0(\Omega;\mathbb R^N)$ as the closure of
$C_c^\infty(\Omega;\mathbb R^N)$ in this norm. We write
$v\in W^{1,\varphi}_{\mathrm{loc}}(\Omega;\mathbb R^N)$ if
$v|_U\in W^{1,\varphi}(U;\mathbb R^N)$ for every open
$U\Subset\Omega$.

Since $\Psii(x,t)\ge G(t)$, we have the continuous embeddings
\[
W^{1,\Psii}(\Om)\hookrightarrow W^{1,G}(\Om)
\hookrightarrow W^{1,1}(\Om).
\]
Moreover, the $\Delta_2$ and $\nabla_2$ conditions ensure that
$L^\Psii(\Om)$, $W^{1,\Psii}(\Om)$, and $W_0^{1,\Psii}(\Om)$
are reflexive Banach spaces.

If $\varphi(x,t)=\Phi(t)$, these definitions give the usual
Orlicz and Orlicz--Sobolev spaces. When $N=1$, we omit the target
space $\mathbb R$ from the notation. For a detailed treatment of Musielak--Orlicz spaces and the
corresponding Sobolev spaces, we refer the reader to
\cite{harjulehto2019generalized,Benkirane_Musielak_2014,Diening_2005,Fan_2012,Fan_2010,Harjulehto_2016,Musielak_1983}
and the references therein.

Before proceeding further, we make a few remarks regarding the variational problems considered in this paper.

\begin{remark}\label{rem:admissible}
Let $B\Subset\Om$ be a ball. Under the gap condition~\eqref{eq:113},
the approximation argument in
\cite[proof of Theorem~3.1]{Baasandorj_2025} ensures that
every bounded $v\in W^{1,\Psii}(B)$ with compact
support in $B$ belongs to $W_0^{1,\Psii}(B)$.
Indeed, the mollifications remain compactly supported in $B$,
and convergence of the energy, together with convergence in
measure of the gradients and the $\Delta_2$ condition,
gives convergence in $W^{1,\Psii}(B)$.
\end{remark}

\begin{remark}[Existence of minima]\label{rem:existence}
The growth condition \eqref{eq:Ggrowth} and Young's
inequality \eqref{eq:Young} yield the coercivity estimate
\begin{equation}\label{eq:coercivity}
\mathcal F(v,\Om)\ge
\frac12\int_\Om\Psii(x,|Dv|)\,dx
-c\int_\Om\Psii(x,|F|)\,dx,
\end{equation}
where $c\equiv c(L,s(G),s(H))$, for every
$v\in W^{1,1}(\Om)$ such that
$\Psii(\cdot,|Dv|)\in L^1(\Om)$.

Using \eqref{eq:coercivity}, the bound $\Psii(x,t)\ge G(t)$,
and the Orlicz--Poincar\'e inequality, existence and
uniqueness of a solution to the variational Dirichlet problem
\[
\left\{
\begin{aligned}
u &\longrightarrow \min_v \mathcal F(v,\Om),\\
v &\in u_0+W_0^{1,1}(\Om),\quad
\Psii(\cdot,|Dv|)\in L^1(\Om),
\end{aligned}
\right.
\]
follow from the direct method of the calculus of variations
and the strict convexity of $G$, whenever $\Om$ is a bounded
Lipschitz domain and $u_0\in W^{1,\Psii}(\Om)$.
This result holds for $0\le a\in L^\infty(\Om)$,
without assuming \eqref{eq:113} or \eqref{eq:127}.
If the minimizer $u$ is bounded, then
$u\in W^{1,\Psii}(\Om)$.
\end{remark}

\begin{remark}[Homogeneous comparison problem]
\label{rem:comparison-existence}
Let $B\Subset\Om$ be a ball and
$w_0\in W^{1,\Psii}(B)\cap L^\infty(B)$.
Under the gap condition~\eqref{eq:113}, the Dirichlet problem
\[
\left\{
\begin{aligned}
w&\longrightarrow\min_v\mathcal P(v,B),\\
v&\in w_0+W_0^{1,\Psii}(B)
\end{aligned}
\right.
\]
admits a unique minimizer $w$. Moreover, as in
\cite[Chapter~7]{Baasandorj_2025}, we have
\begin{equation}\label{eq:maximum-principle}
\operatorname*{ess\,inf}_B w_0
\le w\le
\operatorname*{ess\,sup}_B w_0
\qquad\text{a.e. in }B.
\end{equation}
Indeed, the $\Delta_2$ condition, truncation of a minimizing
sequence in $w_0+C_c^\infty(B)$, and
Remark~\ref{rem:admissible} yield a minimizing sequence
bounded in $W^{1,\Psii}(B)$ satisfying the bounds in
\eqref{eq:maximum-principle}. Existence follows from the
direct method and uniqueness from the strict convexity of $G$.
\end{remark}

\subsection{Auxiliary lemmas}\label{subsec:auxiliary-lemmas}
We recall several results and establish the auxiliary lemmas required for the proof of the main theorem. We begin with a Sobolev--Poincar\'e inequality due to~\cite[Remark~4.1]{Baasandorj_2025}.

\begin{proposition}[Sobolev--Poincar\'e]\label{prop:sobpoin}
Suppose that the gap condition~\eqref{eq:113} holds.
Let $v\in W^{1,\Psii}(B_R)\cap L^\infty(B_R)$,
with $B_R\subset\Om$ and $0<R\le1$.
Then there exist $\theta\equiv \theta(n,s(G),s(H))\in(0,1)$
and $c\equiv c(n,s(G),s(H))>0$ such that
\begin{equation}\label{eq:sobpoin}
\dashint_{B_R}\Psii\Big(x,\frac{|v-(v)_{B_R}|}{R}\Big)\,dx
\le c\,\lambda_{sp}
\left[\dashint_{B_R}[\Psii(x,|Dv|)]^\theta\,dx
\right]^{1/\theta},
\end{equation}
where
\[\lambda_{sp}:=1+[a]_{0,\alpha}\lambda_2 \big(1+\|v\|_{L^\infty(B_R)}\big).\]
\end{proposition}

We next recall the iteration lemma from
\cite[Lemma~7.3]{2003_Giusti_Direct_methods_in_the_calculus_of_variations},
which we use to prove local H\"older continuity in Theorem~\ref{thm:holder_cts}.

\begin{lemma}[Abstract iteration]\label{lem:giaquinta}
Let $\phi:[0,\bar R]\to[0,\infty)$ be nondecreasing, and suppose there exist $A, \alpha, \beta > 0$ and $B, \varepsilon \ge 0$ with $\beta < \alpha$ such that
\[
\phi(\varrho)\ \le\ A\left[\left(\frac{\varrho}{R}\right)^\alpha + \varepsilon\right]\phi(R)+B R^\beta\qquad\text{for all }0<\varrho\le R\le\bar R.
\]
Then there exists $\varepsilon_0\equiv \varepsilon_0(A,\alpha,\beta)>0$ such that if $\varepsilon<\varepsilon_0$, then $$\phi(\varrho)\le c(A,\alpha,\beta)\left[\Big(\frac{\varrho}{R}\Big)^\beta\phi(R)+B\varrho^\beta\right]$$ for all $0<\varrho\le R\le\bar R$.
\end{lemma}

The constant in the Morrey type decay estimate of~\cite[Theorem~1.2]{Baasandorj_2025} depends on the distance to the boundary. We rescale their estimate as in
\cite[Proposition~3.4]{Colombo2015a} to obtain a constant
independent of $R$.

\begin{proposition}[Morrey type decay]\label{prop:step5}
Let $w\in W^{1,\Psii}(B_R)\cap L^\infty(B_R)$ be a local minimizer of
$v\mapsto\int_{B_R}\Psii(x,|Dv|)\,dx$ under the gap condition~\eqref{eq:113}.
Then for every $\sigma\in(0,n)$ there is a constant
$c\equiv c(\data,\sigma,\|w\|_{L^\infty(B_R)})$ such that
\begin{equation}\label{eq:step5}
 \int_{B_\varrho}\Psii(x,|Dw|)\,dx
 \le c\left(\frac{\varrho}{R}\right)^{n-\sigma}
       \int_{B_R}\Psii(x,|Dw|)\,dx
 \qquad (0<\varrho\le R\le1)
\end{equation}
for concentric balls $B_\varrho\subset B_R$. The constant $c$
is independent of $R$ and is a nondecreasing function of $\|w\|_{L^\infty(B_R)}$.
\end{proposition}

\begin{proof}
Let $B_R=B_R(x_0)$ and set
\[
 \widetilde w(y):=w(x_0+Ry),\qquad y\in B_1,
 \qquad a_R^-:=\inf_{B_R}a.
\]
Since $D\widetilde w(y)=R Dw(x_0+Ry)$, a change of variables
shows that $\widetilde w$ is a local minimizer in $B_1$ for the
density
\[
 \widetilde{\Psii}(y,t)
 :=\Psii(x_0+Ry,t/R)
 =\widetilde G(t)+\widetilde a(y)\widetilde H(t),
\]
where
\[
\begin{aligned}
 \widetilde G(t)&:=G(t/R)+a_R^-H(t/R),\qquad
 \widetilde H(t):=R^\alpha H(t/R),\\
 \widetilde a(y)&:=\frac{a(x_0+Ry)-a_R^-}{R^\alpha}.
\end{aligned}
\]
Rescaling preserves the index bounds for $G$ and $H$. Thus
$\widetilde G$ and $\widetilde H$ also belong to $\mathcal N$ with
common index $s_0$. Moreover,
\[
 [\widetilde a]_{0,\alpha;B_1}\le [a]_{0,\alpha;B_R},
 \qquad
 \|\widetilde a\|_{L^\infty(B_1)}
 \le 2^\alpha[a]_{0,\alpha;B_R}.
\]
Using the gap condition~\eqref{eq:113} and $R\le1$,
we also have
$$\frac{\widetilde H(t)}{\widetilde G(t)}
 \le R^\alpha\frac{H(t/R)}{G(t/R)}
 \le \lambda_2(R^\alpha+t^\alpha)
 \le \lambda_2(1+t^\alpha)
 \qquad\text{for every }t>0.$$
Finally, $\|\widetilde w\|_{L^\infty(B_1)}=\|w\|_{L^\infty(B_R)}$.
Since \eqref{eq:step5} is invariant under multiplication of
$\widetilde G$ and $\widetilde H$ by the same positive constant, we may
assume that $\widetilde G(1)=1$ as in Remark~\ref{rem:normalization}.
Hence none of the bounds above depends on $R$.

We apply \cite[Theorem~1.2]{Baasandorj_2025} with
$\Om_0=B_{3/4}\Subset B_1=\Om$.
For $0<\varrho<R/2$, this gives
\[
 \int_{B_{\varrho/R}}\widetilde{\Psii}(y,|D\widetilde w|)\,dy
 \le c\left(\frac{2\varrho}{R}\right)^{n-\sigma}
       \int_{B_{1/2}}\widetilde{\Psii}(y,|D\widetilde w|)\,dy.
\]
Here $c\equiv c(\data,\sigma,\|w\|_{L^\infty(B_R)})$ is independent of $R$
and can be chosen nondecreasing in $\|w\|_{L^\infty(B_R)}$.

Scaling back gives \eqref{eq:step5} for $0<\varrho<R/2$.
For $R/2\le\varrho\le R$, the estimate follows from
$B_\varrho\subset B_R$.
\end{proof}

\begin{remark}[Euler--Lagrange equation]\label{rem:EL}
From the minimality of $u$, we obtain
\begin{equation}\label{eq:EL}
\int_B\langle A_\Psii(x,Du),D\varphi\rangle\,dx
=
\int_B\langle\mathcal G(x,F),D\varphi\rangle\,dx
\end{equation}
for every ball $B\Subset\Om$ and every
$\varphi\in W_0^{1,\Psii}(B)$.
The admissibility of these test functions follows from
Definition~\ref{def:local-minimizer}, so no density
argument is needed.
\end{remark}

Before presenting the proof of local H\"older continuity, we establish a Caccioppoli
inequality for bounded local minimizers of $\mathcal F$.

\begin{lemma}[Caccioppoli inequality]\label{lem:cacc-F}
Suppose that the gap condition~\eqref{eq:113} holds. Let $u\in W^{1,\Psi}_{\mathrm{loc}}(\Om)\cap L^\infty(\Om)$ be a local minimizer of $\mathcal F$
with $\Psi(x,|F|)\in L^1(\Om)$. Then, the inequality 
\begin{equation}\label{eq:cacc-F}
\int_{B_{R/2}}\Psi(x,|Du|)\,dx\le c\int_{B_R}\Psi\Big(x,\frac{|u-(u)_{B_R}|}{R}\Big)\,dx
+c\int_{B_R}\Psi(x,|F|)\,dx
\end{equation}
holds for every ball $B_R\Subset\Om$, where $c\equiv c(s(G), s(H),L)$.
\end{lemma}

\begin{proof}
Let $\eta\in C_c^\infty(B_R)$ be such that $0\le\eta\le1$,
$\eta\equiv1$ on $B_{R/2}$, and $|D\eta|\le4/R$.
Set
\[
\varphi:=\eta^m(u-(u)_{B_R}),
\qquad m:=1+s_0.
\]
Since $u$ is bounded, $\varphi\in W_0^{1,\Psii}(B_R)$
by Remark~\ref{rem:admissible}.
Testing \eqref{eq:EL} with $\varphi$, we obtain 
\begin{equation}\label{eq:I123}
\int_{B_R}\eta^{m}\Psi(x,|Du|)\,dx\le\mathrm I_1+\mathrm I_2+\mathrm I_3,
\end{equation}
where
\begin{align*}
\mathrm I_1&:=c\int_{B_R}\eta^{m-1}\left(G'(|Du|)+a(x)H'(|Du|)\right)\,\frac{|u-(u)_{B_R}|}{R}\,dx,\\
\mathrm I_2&:=c\int_{B_R}\eta^{m-1}\left(G'(|F|)+a(x)H'(|F|)\right)\,\frac{|u-(u)_{B_R}|}{R}\,dx,\\
\mathrm I_3&:=c\int_{B_R}\eta^{m}\left(G'(|F|)+a(x)H'(|F|)\right)\,|Du|\,dx .
\end{align*}
Applying Young's inequality with $\Phi=G$ and $\Phi=H$ and performing standard calculations, for every $\varepsilon\in(0,1]$, we obtain
\begin{align*}
\mathrm I_1&\le c\,\ve\int_{B_R}\eta^{m}\Psi(x,|Du|)\,dx+c_\ve\int_{B_R}\Psi\Big(x,\frac{|u-(u)_{B_R}|}{R}\Big)\,dx,\\
\mathrm I_2&\le c\int_{B_R}\Psi\Big(x,\frac{|u-(u)_{B_R}|}{R}\Big)\,dx+c\int_{B_R}\Psi(x,|F|)\,dx,\\
\mathrm I_3&\le c\,\ve\int_{B_R}\eta^{m}\Psi(x,|Du|)\,dx+c_\ve\int_{B_R}\Psi(x,|F|)\,dx .
\end{align*}
Here $c$ depends only on $s(G)$, $s(H)$, and $L$,
while $c_\varepsilon$ additionally depends on $\varepsilon$.
Inserting these bounds into \eqref{eq:I123}, choosing $\varepsilon$ small enough, and reabsorbing terms, we obtain \eqref{eq:cacc-F}.
\end{proof}

We conclude this section with a proof of local H\"older continuity
for bounded minimizers of $\mathcal F$ using a comparison argument.

\begin{theorem}[Local H\"older continuity]\label{thm:holder_cts}
Let $u\in W^{1,\Psii}_{\mathrm{loc}}(\Om)\cap L^\infty(\Om)$
be a local minimizer of $\mathcal F$ in \eqref{eq:functional},
under the gap condition~\eqref{eq:113} and the decay condition~\eqref{eq:127}, with
$\Psii(\cdot,|F|)\in L^1(\Om)$. Set
$\gamma:=1-\kappa\in(0,1)$. Then, for every
$\Om'\Subset\Om$,
\begin{equation}\label{eq:conclusion}
u\in C^{0,\gamma}(\Om'),\qquad
[u]_{0,\gamma;\Om'}
\le c\bigl(\data,\operatorname{dist}(\Om',\partial\Om)\bigr),
\end{equation}
where $\data$ is defined in \eqref{data}.
\end{theorem}

\begin{proof}
Since \eqref{eq:conclusion} is invariant under the replacement in
Remark~\ref{rem:normalization}, we may assume that $G(1)=1$ and
$H(1)\le2\lambda_2$. Fix $\Om'\Subset\Om$ and set
$$d:=\operatorname{dist}(\Om',\partial\Om),
 \qquad R_0:=\min\left\{\frac12,\frac d4\right\}.$$
Let $x_0\in\Om'$ and $0<R\le R_0$. We write
$B_\varrho=B_\varrho(x_0)$ and note that
$B_{2R_0}(x_0)\Subset\Om$.

Let $w$ minimize
$\mathcal P(\cdot,B_R)$ in $u+W_0^{1,\Psii}(B_R)$. Remark~\ref{rem:comparison-existence}
gives
\[
\|w\|_{L^\infty(B_R)}\le\|u\|_{L^\infty(\Om)}.
\]
Testing \eqref{eq:EL} for $u$ and the corresponding
homogeneous equation for $w$ with
$u-w\in W_0^{1,\Psii}(B_R)$ and subtracting, we obtain
\begin{equation*}
\int_{B_R}\langle A_\Psii(x,Du)-A_\Psii(x,Dw),Du-Dw\rangle\,dx\ =\ \int_{B_R}\langle\mathcal G(x,F),Du-Dw\rangle\,dx.
\end{equation*}
Using \eqref{eq:monotone}, \eqref{eq:Ggrowth}, and Young's inequality, we get
\begin{align*}
&\int_{B_R}\big[|V_G(Du)-V_G(Dw)|^2+a(x)|V_H(Du)-V_H(Dw)|^2\big]\,dx\\
&\qquad\le\varepsilon\int_{B_R}\Psii(x,|Du|)\,dx+\varepsilon\int_{B_R}\Psii(x,|Dw|)\,dx+c_\varepsilon\int_{B_R}\Psii(x,|F|)\,dx.
\end{align*}
The minimality of $w$ gives 
\begin{align}\label{eq:Dbound}
&\int_{B_R}\Big[|V_G(Du)-V_G(Dw)|^2
+a(x)|V_H(Du)-V_H(Dw)|^2\Big]\,dx\nonumber\\
&\qquad\le\ c\varepsilon\int_{B_R}\Psii(x,|Du|)\,dx+c_\varepsilon\int_{B_R}\Psii(x,|F|)\,dx.
\end{align}
Using \eqref{eq:Phi-growth} and \eqref{vector_field} for $\Phi=G,H$, we obtain
\[
\begin{aligned}
\Psi(x,|Du|)&\le C\Psi(x,|Dw|)\\
&\quad+C\big[|V_G(Du)-V_G(Dw)|^2+a(x)|V_H(Du)-V_H(Dw)|^2\big].
\end{aligned}
\]
Therefore, integrating over $B_\varrho$, we get
\begin{align*}
&\int_{B_\varrho}\Psi(x,|Du|)\,dx\le C\int_{B_\varrho}\Psi(x,|Dw|)\,dx\\
&\qquad+C\int_{B_\varrho}\big[|V_G(Du)-V_G(Dw)|^2+a(x)|V_H(Du)-V_H(Dw)|^2\big]\,dx.
\end{align*}

Since $\|w\|_{L^\infty(B_R)}\le\|u\|_{L^\infty(\Omega)}$,
Proposition~\ref{prop:step5} applies with a constant independent
of $R$. Combining \eqref{eq:step5} with \eqref{eq:Dbound}, we obtain 
\begin{align}\label{eq:comp_est}
\int_{B_\varrho}\Psii(x,|Du|)\,dx\ &\le\ c\Big[\Big(\frac\varrho R\Big)^{n-\sigma}+\varepsilon\Big]\int_{B_R}\Psii(x,|Du|)\,dx\nonum\\
&\qquad+c_\varepsilon\int_{B_R}\Psii(x,|F|)\,dx
\end{align}
for $0<\varrho\le R\le R_0$ and $\sigma\in(0,n)$.

Multiplying \eqref{eq:127} by $|B_\varrho|$ gives
\begin{equation}\label{eq:datum-integrated}
 \int_{B_\varrho}\Psii(x,|F|)\,dx
 \le c_F'\varrho^n G(\varrho^{-\kappa}),
 \qquad c_F':=\omega_n c_F,
\end{equation}
for every $B_\varrho\subset\Om$ with $0<\varrho\le1$, where $\omega_n:=|B_1|$. Set $p_G^-:=1+1/s(G)$ and define
\[
 \phi(\varrho):=\frac{1}{G(\varrho^{-\kappa})}\int_{B_\varrho}\Psii(x,|Du|)\,dx
 \qquad\text{for }0<\varrho\le R_0,\qquad \phi(0):=0.
\]
The function $\phi$ is nondecreasing, since $\int_{B_\varrho}\Psii(x,|Du|)\,dx$
is nondecreasing and $G(\varrho^{-\kappa})$ is decreasing.
The lower bound in \eqref{eq:index} gives
\[
 \frac{G(R^{-\kappa})}{G(\varrho^{-\kappa})}
 \le \left(\frac{\varrho}{R}\right)^{\kappa p_G^-}
 \qquad\text{for }0<\varrho\le R \le R_0.
\]
Dividing \eqref{eq:comp_est} by $G(\varrho^{-\kappa})$ and
using \eqref{eq:datum-integrated} and the preceding estimate,
we obtain
\[
 \phi(\varrho)
 \le c\left[
      \left(\frac{\varrho}{R}\right)^{n-\sigma+\kappa p_G^-}
      +\varepsilon\right]\phi(R)
 +c_\varepsilon c_F'R^n
 \qquad\text{for }0<\varrho\le R\le R_0.
\]
Choose $\sigma=\frac12\min\{n,\kappa p_G^-\}$, so that
$n-\sigma+\kappa p_G^->n$. We can then fix $\varepsilon$
sufficiently small and apply Lemma~\ref{lem:giaquinta}
with exponents $n-\sigma+\kappa p_G^-$ and $n$. This yields
\[
 \phi(\varrho)
 \le c\left[
       \left(\frac{\varrho}{R}\right)^n\phi(R)
       +c_F'\varrho^n
      \right].
\]
Multiplying by $G(\varrho^{-\kappa})$, we obtain
\begin{equation}\label{eq:step4result}
 \int_{B_\varrho}\Psii(x,|Du|)\,dx
 \le c\,\varrho^nG(\varrho^{-\kappa})
 \left[
 \frac{1}{R^nG(R^{-\kappa})}\int_{B_R}\Psii(x,|Du|)\,dx+c_F'
 \right],
\end{equation}
for $0<\varrho\le R\le R_0$.

Applying the Caccioppoli inequality
in Lemma~\ref{lem:cacc-F} on $B_{2R_0}$ yields
\begin{align*}
\int_{B_{R_0}}\Psii(x,|Du|)\,dx\ &\le\ c \int_{B_{2R_0}}\Psii\left(x,\frac{|u-(u)_{B_{2R_0}}|}{R_0}\right)\,dx\\
&\qquad+c\int_{B_{2R_0}}\Psii(x,|F|)\,dx.
\end{align*}
Set $\Psii_+(s):=\sup_{x\in\Om}\Psii(x,s)$. Using
$|u-(u)_{B_{2R_0}}|\le 2\|u\|_{L^\infty(\Om)}$ and applying
\eqref{eq:datum-integrated} on $B_{2R_0}$, since $2R_0\le1$, we get
\begin{equation*}
\int_{B_{R_0}}\Psii(x,|Du|)\,dx\ \le\ c R_0^n \left[\Psii_+\left(\frac{2\|u\|_{L^\infty(\Om)}}{R_0}\right) +c_F'G(R_0^{-\kappa})\right].
\end{equation*}
Here we used $G((2R_0)^{-\kappa})\le G(R_0^{-\kappa})$. Combining the above estimate with \eqref{eq:step4result}
at $R=R_0$, we obtain
\[
\int_{B_\varrho}\Psii(x,|Du|)\,dx
\le c\varrho^n G(\varrho^{-\kappa})
\left[
 \frac{\Psii_+(2\|u\|_{L^\infty(\Om)}/R_0)}{G(R_0^{-\kappa})}+c_F'
\right].
\]
Dividing by $|B_\varrho|=\omega_n\varrho^n$, we get
\begin{equation}\label{eq:averaged_energy}
\dashint_{B_\varrho}\Psii(x,|Du|)\,dx
\le \widetilde C G(\varrho^{-\kappa})
\qquad\text{for }0<\varrho\le R_0,
\end{equation}
where $\widetilde C\equiv\widetilde C(\data,R_0)$. Indeed, $G(R_0^{-\kappa})\ge G(1)=1$, and the growth bounds in
\eqref{eq:index} together with Remark~\ref{rem:normalization}
give
$$\Psii_+\left(\frac{2\|u\|_{L^\infty(\Om)}}{R_0}\right)
 \le c(\data,R_0).$$

Proposition~\ref{prop:sobpoin}, Jensen's inequality, and
\eqref{eq:averaged_energy} yield
\begin{equation*}
\dashint_{B_\varrho}
 \Psii\Bigl(x,\frac{|u-(u)_{B_\varrho}|}{\varrho}\Bigr)\,dx
 \le c\lambda_{sp}\dashint_{B_\varrho}\Psii(x,|Du|)\,dx
 \le C\,G(\varrho^{-\kappa}),
\end{equation*}
where $C\equiv C(\data,R_0)$. Since $\Psii\ge G$, Jensen's inequality gives
\begin{equation*}
G\left(\dashint_{B_\varrho}\frac{|u-(u)_{B_\varrho}|}{\varrho}\,dx\right)\ \le\ \dashint_{B_\varrho}G\left(\frac{|u-(u)_{B_\varrho}|}{\varrho}\right)\,dx\ \le\ C G(\varrho^{-\kappa}).
\end{equation*}
The lower bound in \eqref{eq:index} gives $G^{-1}(C G(t))\le C^{s(G)/(1+s(G))}t$ for $C\ge1$. Hence
\begin{equation*}
\dashint_{B_\varrho}\frac{|u-(u)_{B_\varrho}|}{\varrho}\,dx\ \le G^{-1}\bigl(C G(\varrho^{-\kappa})\bigr)
\le C^{s(G)/(1+s(G))}\varrho^{-\kappa}.
\end{equation*}
Multiplying by $\varrho$, we obtain
$$\dashint_{B_\varrho(x_0)}|u-(u)_{B_\varrho(x_0)}|\,dx
 \le C\varrho^{1-\kappa} \qquad\text{for }0<\varrho\le R_0,$$
where $C\equiv C(\data,d)$ is uniform in $x_0$ and $\varrho$, since $R_0$ depends only on $d$.

By the Campanato--Meyers characterization, we get
$$|u(x)-u(y)|\le C|x-y|^{1-\kappa}$$
for $x,y\in\Om'$ with $|x-y|\le R_0/2$. For $|x-y|>R_0/2$, the same bound follows directly from
$|u(x)-u(y)|\le 2\|u\|_{L^\infty(\Om)}$. Thus
$$[u]_{0,1-\kappa;\Om'}
 \le c\bigl(\data,\operatorname{dist}(\Om',\partial\Om)\bigr),$$
which proves \eqref{eq:conclusion}.
\end{proof}

\section{Comparison estimates}\label{sec_comparison}

\noi In this section, we establish the comparison estimates and the
Lipschitz bound needed for the proof of Theorem~\ref{thm:main}. Following the proofs of \cite[Theorem 2.1]{Baasandorj2020} and \cite[Theorem 1.2]{Colombo2016}, we start with a covering argument. Throughout this section, we fix an open set
$\Om_0\Subset\Om$ and set $d:=\operatorname{dist}(\Om_0,\partial\Om)$. Let $B_R\equiv B_R(x_0)\subset\Om_0$
with $R\le r$ ($r\le1$ is fixed later), and select
$r_1,r_2$ with $R/2\le r_1<r_2\le R$. For $R/2\le s\le R$ and $\lambda>0$, set
\[
E_\lambda^s:=\{x\in B_s(x_0):\Psi(x,|Du|)>\lambda\}.
\]
For $M\ge1$ (fixed in Section~\ref{Sec_main}) and any $B_\rho(y_0)\subset B_R$, we denote
\[
T(B_\rho(y_0)):=\dashint_{B_\rho(y_0)}\big[\Psi(x,|Du|)+M\Psi(x,|F|)\big]\,dx.
\]
By the Lebesgue differentiation theorem, we have
\begin{equation}\label{exit_1}
    \lim_{\rho\to0}T(B_\rho(y_0))>\lambda
\text{ for a.e.}\ y_0\in E_\lambda^s.
\end{equation}
If $y_0\in B_{r_1}$ and $\rho\in[\frac{r_2-r_1}{160},r_2-r_1]$,
then $B_\rho(y_0)\subset B_{r_2}$ and
\begin{equation}\label{exit_2}
T(B_\rho(y_0))\le\frac{160^nr_2^n}{(r_2-r_1)^n}\dashint_{B_{r_2}}[\Psi(x,|Du|)+M\Psi(x,|F|)]\,dx=:\lambda_0.
\end{equation}
Let $\lambda>\lambda_0$. Since $\rho\mapsto T(B_\rho(y_0))$ is continuous,
for a.e.\ $y_0\in E_\lambda^{r_1}$ there exists an \emph{exit radius}
$\rho_{y_0}<\frac{r_2-r_1}{160}$ such that
\begin{equation}\label{ball_def_1}
T(B_{\rho_{y_0}}(y_0))=\lambda\quad\text{and}\quad T(B_\rho(y_0))<\lambda\ \text{ for every }\rho\in(\rho_{y_0},r_2-r_1].
\end{equation}
By Vitali's covering lemma, there is a countable disjoint subfamily of balls
$\{\tilde B_i\}=\{B_{\rho_{y_i}}(y_i)\}$ with 
\begin{equation}\label{ball_def_2}
    E_\lambda^{r_1}\subset\bigcup_i5\tilde B_i \quad\text{(up to a null set)}.
\end{equation}
We now define the balls used in the comparison estimates by
\[
x_i:=y_i,\qquad\varrho_i:=40\,\rho_{y_i},\qquad B_i:=B_{\varrho_i}(x_i)=40\tilde B_i ,
\]
so that
$$B_{\varrho_i/8}(x_i)=5\tilde B_i,\qquad4B_i=160\tilde B_i .$$
Hence $E_\lambda^{r_1}\subset\bigcup_i B_{\varrho_i/8}$ up to a null set and, since $y_i\in B_{r_1}$ and $160\rho_{y_i}<r_2-r_1$,
\[
4B_i\subset B_{r_2},\qquad
\varrho_i<\frac{r_2-r_1}{4}\le\frac R8\le\frac r8\le\frac18,\qquad R_i=2\varrho_i<\frac r4 .
\]
Moreover, since $160\rho_{y_i}\in(\rho_{y_i},r_2-r_1]$, we get
\begin{equation}\label{eq:exitID}
\begin{aligned}
T(\tilde B_i)&=\dashint_{\tilde B_i}\big[\Psi(x,|Du|)+M\Psi(x,|F|)\big]\,dx=\lambda,\\
T(4B_i)&=\dashint_{4B_i}\big[\Psi(x,|Du|)+M\Psi(x,|F|)\big]\,dx\le\lambda .
\end{aligned}
\end{equation}

\subsection{First comparison estimate}
For each ball $B_i$ selected above, we can now prove a first comparison result.

\begin{lemma}\label{lem:data}
Let $w_i$ solve the following Dirichlet problem
\[
\left\{
\begin{aligned}
 w_i &\longrightarrow \min_v \mathcal P(v,4B_i),\\
 v &\in u+W_0^{1,\Psii}(4B_i).
\end{aligned}
\right.
\]
Then for every $\varepsilon\in(0,1)$ there is $c_\varepsilon\equiv c_\varepsilon(\data,\varepsilon)$ such that
\begin{align*}
&\dashint_{B_{\varrho_i/8}}\Big[|V_G(Dw_i)-V_G(Du)|^2+a(x)|V_H(Dw_i)-V_H(Du)|^2\Big]\,dx\\
&\qquad\le\varepsilon\dashint_{4B_i}\Psi(x,|Du|)\,dx+c_\varepsilon\dashint_{4B_i}\Psi(x,|F|)\,dx. 
\end{align*}

\end{lemma}
\begin{proof}
The function $u-w_i\in W_0^{1,\Psi}(4B_i)$ is admissible in the weak formulations of both $u$
and $w_i$ (this is justified exactly as in \cite[Step~2]{Baasandorj2020}). Subtracting the two formulations, we get
\[
\int_{4B_i}\langle A_\Psii(x,Du)-A_\Psii(x,Dw_i),Du-Dw_i\rangle\,dx=\int_{4B_i}\langle \mathcal G(x,F),Du-Dw_i\rangle\,dx .
\]
Arguing as in \cite{Baasandorj2020}, we obtain
\begin{align*}
&\int_{4B_i}\Big[|V_G(Du)-V_G(Dw_i)|^2+a(x)|V_H(Du)-V_H(Dw_i)|^2\Big]\,dx\\
&\qquad\le c\int_{4B_i}\big[G'(|F|)+a(x)H'(|F|)\big]\big(|Du|+|Dw_i|\big)\,dx\\
&\qquad\le c\,\varepsilon\int_{4B_i}\big[\Psi(x,|Du|)+\Psi(x,|Dw_i|)\big]\,dx+c\,c_{\varepsilon}\int_{4B_i}\Psi(x,|F|)\,dx\\
&\qquad\le2c\,\varepsilon\int_{4B_i}\Psi(x,|Du|)\,dx+c_{\varepsilon}\int_{4B_i}\Psi(x,|F|)\,dx,
\end{align*}
with $c\equiv c(\data)$ and $c_{\varepsilon}\equiv c_{\varepsilon}(\data,\ve)$.
\end{proof}

\subsection{Second comparison and phase estimates}
Let $w_i$ be as in Lemma~\ref{lem:data}. Recall that
$R_i=2\varrho_i$ and set
\[
 a_i:=\inf_{2B_i}a,\qquad
 \Psii_i^-(t):=G(t)+a_iH(t).
\]
We consider the following Dirichlet problem
\begin{equation}\label{second_comp}
 \left\{
 \begin{aligned}
 v_i &\longrightarrow \min_v
 \int_{B_{R_i/8}}\Psii_i^-(|Dv|)\,dx,\\
 v &\in w_i+W_0^{1,\Psii_i^-}(B_{R_i/8}).
 \end{aligned}
 \right.
\end{equation}

\begin{lemma}[Second comparison estimate]\label{lem:frozen}
Let $\gamma$ be the H\"older exponent in
Theorem~\ref{thm:holder_cts} and
$d:=\operatorname{dist}(\Om_0,\partial\Om)$.
There exist $s_1\equiv s_1(\data)\in(0,1]$ and
$R_*\equiv R_*(\data,d)\in(0,1]$ such that,
for $R_i\le R_*$, the minimizer $v_i$ of \eqref{second_comp}
satisfies
\begin{equation}\label{eq:finalcomparison-energy}
\begin{aligned}
 \dashint_{B_{\varrho_i/4}}&
 \Bigl[|V_G(Dw_i)-V_G(Dv_i)|^2
       +a_i|V_H(Dw_i)-V_H(Dv_i)|^2\Bigr]\,dx\\
 &\qquad\le
 C\varrho_i^{\frac{\alpha\gamma s_1}{1+s(H)}}
 \dashint_{4B_i}\Psii(x,|Du|)\,dx,
\end{aligned}
\end{equation}
where $C\equiv C(\data,d)$.
\end{lemma}

\begin{proof}
By the variational maximum principle, we have
\[
 \|w_i\|_{L^\infty(4B_i)}
 \le \|u\|_{L^\infty(\Om)},\qquad
 \operatorname{osc}_{4B_i}w_i
 \le \operatorname{osc}_{4B_i}u.
\]
Since $4B_i\subset\Om_0$, Theorem~\ref{thm:holder_cts} gives
\[
 \operatorname{osc}_{4B_i}w_i
 \le [u]_{0,\gamma;\Om_0}(4R_i)^\gamma
 \le C R_i^\gamma,
\]
where $C\equiv C(\data,d)$. In the following,
$R_*$ is chosen sufficiently small so that
\[
 \|w_i-(w_i)_{B_i}\|_{L^\infty(4B_i)}\le1.
\]
Since the functional depends only on the gradient,
$w_i-(w_i)_{B_i}$ is also a local minimizer of $\mathcal P$.

We divide the proof into three steps.

\medskip
\noindent\emph{Step 1. Rescaling and energy estimates.}
We define the excess functional
\[
 E_i:=(\Psii_i^-)^{-1}
 \left(
 \dashint_{B_i}\Psii_i^-
 \left(\frac{|w_i-(w_i)_{B_i}|}{R_i}\right)\,dx
 \right).
\]
If $E_i=0$, then $w_i$ is constant on $B_i$ and the estimate is
immediate. We therefore assume $E_i>0$. By monotonicity of
$\Psii_i^-$, we get
\begin{equation}\label{eq:71}
 E_i\le\frac{\operatorname{osc}_{B_i}w_i}{R_i}
 \le C R_i^{\gamma-1}.
\end{equation}
Following the scaling argument in
\cite[Chapter~7]{Baasandorj_2025}, we set
\[
 \bar w_i(y):=
 \frac{w_i(x_i+R_i y)-(w_i)_{B_i}}{E_iR_i},
\]
and define
\begin{gather*}
 \bar G_i(t):=\frac{G(E_it)}{\Psii_i^-(E_i)},
 \qquad
 \bar H_i(t):=\frac{H(E_it)}{H(E_i)},\\
 \bar a_i(y):=
 a(x_i+R_i y)\frac{H(E_i)}{\Psii_i^-(E_i)},
 \qquad
 \bar a_i^0:=a_i\frac{H(E_i)}{\Psii_i^-(E_i)}.
\end{gather*}
Set
\[
 \bar{\Psii}_i(y,t):=\bar G_i(t)+\bar a_i(y)\bar H_i(t),
 \qquad
 \bar{\Psii}_{0,i}(t):=\bar G_i(t)+\bar a_i^0\bar H_i(t).
\]
Observe that
\[
 \bar{\Psii}_{0,i}(t)
 =\frac{\Psii_i^-(E_it)}{\Psii_i^-(E_i)},
 \qquad
 \bar{\Psii}_{0,i}(1)=\bar H_i(1)=1.
\]
The functions $\bar G_i$, $\bar H_i$, and $\bar{\Psii}_{0,i}$
belong to $\mathcal N$ with indices bounded by $s_0$.

Applying \cite[Lemma~5.2]{Baasandorj_2025} to the positive
and negative parts of $w_i-(w_i)_{B_i}$, with
$R=R_i$, $R_1=R_i/4$, and $R_2=R_i/2$, gives
\begin{equation}\label{eq:caccioppoli-wi}
\begin{aligned}
 \dashint_{B_{R_i/4}}\Psii(x,|Dw_i|)\,dx
 &\le c\dashint_{B_i}
 \Psii_i^-\left(\frac{|w_i-(w_i)_{B_i}|}{R_i}\right)\,dx\\
 &=c\Psii_i^-(E_i).
\end{aligned}
\end{equation}
It follows from \cite[Theorem~5.5]{Baasandorj_2025} that there exists
$\delta_0\equiv \delta_0(\data)>0$ such that
\[
 \left(
 \dashint_{B_{R_i/8}}[\Psii(x,|Dw_i|)]^{1+\delta_0}\,dx
 \right)^{\frac{1}{1+\delta_0}}
 \le c\dashint_{B_{R_i/4}}\Psii(x,|Dw_i|)\,dx
 \le c\Psii_i^-(E_i).
\]
Here the constants depend only on $\data$. As $D\bar w_i(y)=Dw_i(x_i+R_i y)/E_i$, we have
\[
 \bar{\Psii}_i(y,|D\bar w_i(y)|)
 =
 \frac{\Psii(x_i+R_i y,|Dw_i(x_i+R_i y)|)}
 {\Psii_i^-(E_i)}.
\]
Thus the preceding two estimates become
\begin{equation}\label{eq:normalized-energy}
 \dashint_{B_{1/4}}\bar{\Psii}_i(y,|D\bar w_i|)\,dy
 \le c
\end{equation}
and
\begin{equation}\label{eq:normalized-higher}
 \left(
 \dashint_{B_{1/8}}
 [\bar{\Psii}_i(y,|D\bar w_i|)]^{1+\delta_0}\,dy
 \right)^{\frac{1}{1+\delta_0}}
 \le c.
\end{equation}
Since $\bar a_i^0\le\bar a_i(y)$ on $B_1$, both estimates
also hold with $\bar{\Psii}_{0,i}$ in place of
$\bar{\Psii}_i$.

\medskip
\noindent\emph{Step 2. Estimate of the frozen equation.}
Let
\[
 \bar A_{0,i}(z):=D_z\bar{\Psii}_{0,i}(|z|),
 \qquad
 \bar A_i(y,z):=D_z\bar{\Psii}_i(y,|z|).
\]
Since $\bar{\Psii}_{0,i}\in\mathcal N$ with index
$s_0$, the operator $\bar A_{0,i}$ satisfies
the conditions in \cite[(6.2)]{Baasandorj_2025} with constants
depending only on $s(G)$ and $s(H)$.

Using the minimality of $w_i$ and a change of variables, we obtain
\[
 \dashint_{B_{1/8}}
 \langle\bar A_i(y,D\bar w_i),D\varphi\rangle\,dy=0
\]
for every $\varphi\in C_c^\infty(B_{1/8})$. Therefore,
\begin{equation}\label{eq:testing}
\begin{aligned}
 &\left|\dashint_{B_{1/8}}
 \langle\bar A_{0,i}(D\bar w_i),D\varphi\rangle\,dy\right|\\
 &\quad\qquad\le c\dashint_{B_{1/8}}
 \delta_i(y)\frac{\bar H_i(|D\bar w_i|)}{|D\bar w_i|}\,dy\,
 \|D\varphi\|_{L^\infty(B_{1/8})},
\end{aligned}
\end{equation}
where
\[
 \delta_i(y):=\bar a_i(y)-\bar a_i^0,\qquad
 I_i:=\|\delta_i\|_{L^\infty(B_{1/8})}.
\]
We set the quotient equal to zero when $D\bar w_i=0$, since
$\bar H_i(t)/t\to0$ as $t\to0^+$. By the choice of $a_i$,
we have $0\le\delta_i(y)\le\bar a_i(y)$ for $y\in B_{1/8}$.

Using the H\"older continuity of $a$, we obtain
\[
 I_i\le [a]_{0,\alpha}(2R_i)^\alpha
 \frac{H(E_i)}{\Psii_i^-(E_i)}
 \le cR_i^\alpha\frac{H(E_i)}{G(E_i)}.
\]
Applying the gap condition \eqref{eq:113} together with \eqref{eq:71},
we have
\begin{equation}\label{eq:di}
 I_i\le cR_i^\alpha(1+E_i^\alpha)
 \le C(R_i^\alpha+R_i^{\alpha\gamma})
 \le C R_i^{\alpha\gamma}.
\end{equation}
We choose $R_*$ sufficiently small so that $I_i\le1$.

Since $\bar H_i(1)=1$, the growth bounds for $\bar H_i$ give
\[
 \frac{\bar H_i(t)}{t}
 \le c\left[
 \bar H_i(t)^{\frac{1}{1+s(H)}}
 +\bar H_i(t)^{\frac{s(H)}{1+s(H)}}\right],
 \qquad t>0.
\]
Using $\delta_i\le I_i\le1$ and $\delta_i\le\bar a_i$, we have
\begin{align*}
 \delta_i\frac{\bar H_i(t)}{t}
 &\le cI_i^{\frac{s(H)}{1+s(H)}}
 \bigl(\bar a_i\bar H_i(t)\bigr)^{\frac{1}{1+s(H)}}\\
 &\quad+cI_i^{\frac{1}{1+s(H)}}
 \bigl(\bar a_i\bar H_i(t)\bigr)^{\frac{s(H)}{1+s(H)}}\\
 &\le cI_i^{\frac{1}{1+s(H)}}
 \bigl[1+\bar a_i\bar H_i(t)\bigr],
\end{align*}
where the last inequality follows from $s(H)\ge1$. It follows from \eqref{eq:normalized-energy} and \eqref{eq:di} that
\begin{equation}\label{eq:closeness}
 \dashint_{B_{1/8}}
 \delta_i(y)\frac{\bar H_i(|D\bar w_i|)}{|D\bar w_i|}\,dy
 \le cI_i^{\frac{1}{1+s(H)}}
 \le C R_i^{\frac{\alpha\gamma}{1+s(H)}}.
\end{equation} 

Combining \eqref{eq:testing} and \eqref{eq:closeness} gives
\[
 \left|\dashint_{B_{1/8}}
 \langle\bar A_{0,i}(D\bar w_i),D\varphi\rangle\,dy\right|
 \le C R_i^{\frac{\alpha\gamma}{1+s(H)}}
 \|D\varphi\|_{L^\infty(B_{1/8})}.
\]
We choose $R_*$ small enough that $C R_i^{\frac{\alpha\gamma}{1+s(H)}}<1$.

\medskip
\noindent\emph{Step 3. Harmonic approximation.}
By \eqref{eq:normalized-energy}, \eqref{eq:normalized-higher},
and the preceding estimate, we can apply
\cite[Lemma~6.1]{Baasandorj_2025} to $\bar w_i$ with
the operator $\bar A_{0,i}$. Hence there exists
$\bar h_i\in\bar w_i+W_0^{1,\bar{\Psii}_{0,i}}(B_{1/8})$
such that
\begin{equation}\label{eq:bar-equation}
 \dashint_{B_{1/8}}
 \langle\bar A_{0,i}(D\bar h_i),D\varphi\rangle\,dy=0
 \quad\text{for every }\varphi\in C_c^\infty(B_{1/8}),
\end{equation}
and
\begin{equation}\label{eq:barcomparison}
\begin{aligned}
 &\dashint_{B_{1/8}}
 \Bigl[
 |V_{\bar G_i}(D\bar w_i)-V_{\bar G_i}(D\bar h_i)|^2
 +\bar a_i^0
 |V_{\bar H_i}(D\bar w_i)-V_{\bar H_i}(D\bar h_i)|^2
 \Bigr]\,dy\\
 &\qquad\le
 C R_i^{\frac{\alpha\gamma s_1}{1+s(H)}},
\end{aligned}
\end{equation}
where $s_1\equiv s_1(\data)\in(0,1]$.

By \eqref{eq:bar-equation} and the convexity of $\bar{\Psii}_{0,i}$,
the function $\bar h_i$ minimizes the corresponding functional. Scaling back,
we set
\[
 v_i(x):=E_iR_i\bar h_i\left(\frac{x-x_i}{R_i}\right)
 +(w_i)_{B_i},\qquad x\in B_{R_i/8}.
\]
Then $v_i$ minimizes \eqref{second_comp} and
\[
 Dv_i(x_i+R_i y)=E_iD\bar h_i(y).
\]
From the definitions of $\bar G_i$ and $\bar H_i$, we have
\[
 V_{\bar G_i}\left(\frac{z}{E_i}\right)
 =\frac{V_G(z)}{\sqrt{\Psii_i^-(E_i)}},
 \qquad
 V_{\bar H_i}\left(\frac{z}{E_i}\right)
 =\frac{V_H(z)}{\sqrt{H(E_i)}}.
\]
Hence \eqref{eq:barcomparison}, after scaling back, gives
\begin{equation}\label{eq:finalcomparison}
\begin{aligned}
 &\dashint_{B_{\varrho_i/4}}
 \Bigl[|V_G(Dw_i)-V_G(Dv_i)|^2
       +a_i|V_H(Dw_i)-V_H(Dv_i)|^2\Bigr]\,dx\\
 &\qquad\le
 C\varrho_i^{\frac{\alpha\gamma s_1}{1+s(H)}}
 \Psii_i^-(E_i).
\end{aligned}
\end{equation}

Since $R_i=2\varrho_i$, the Sobolev--Poincar\'e
inequality for $\Psii_i^-$ and Jensen's inequality give
\begin{equation}\label{E_and_u_est}
\begin{aligned}
 \Psii_i^-(E_i)
 &\le c\left(
 \dashint_{B_i}[\Psii_i^-(|Dw_i|)]^\theta\,dx
 \right)^{1/\theta}\\
 &\le c\dashint_{B_i}\Psii_i^-(|Dw_i|)\,dx\\
 &\le c\dashint_{4B_i}\Psii(x,|Dw_i|)\,dx\\
 &\le c\dashint_{4B_i}\Psii(x,|Du|)\,dx,
\end{aligned}
\end{equation}
where the last inequality follows from the minimality of $w_i$. Combining \eqref{eq:finalcomparison} and \eqref{E_and_u_est}, we conclude \eqref{eq:finalcomparison-energy}.
\end{proof}

The estimate \eqref{eq:finalcomparison-energy} involves
the coefficient $a_i$ instead of $a(x)$. Since $a(x)$ and
$a_i$ need not be comparable on $2B_i$, we follow \cite{Colombo2016} and distinguish
two phases according to the size of $a(\cdot)$ on $2B_i$. Let $K_0\ge4$
be a constant to be fixed towards the end of the proof of
Theorem~\ref{thm:main}. We consider the following two cases:
\begin{align}
 a_i&>K_0[a]_{0,\alpha}\varrho_i^\alpha
 &&\text{$(G,H)$-phase},\label{eq:GH-phase}\\[5pt]
 a_i&\le K_0[a]_{0,\alpha}\varrho_i^\alpha
 &&\text{$G$-phase}.\label{eq:G-phase}
\end{align}

We first consider the $G$-phase. Set
\begin{equation}\label{def_mu_g}
 \mu_G:=\left(1+\frac1{s(G)}\right)
 \frac{\delta_0}{1+\delta_0}>0,
\end{equation}
where $\delta_0$ is the higher integrability exponent used in
\eqref{eq:normalized-higher}.

\begin{lemma}[Estimates in the $G$-phase]\label{lem:Gphase}
Suppose that \eqref{eq:G-phase} holds and $R_i\le R_*$. Then for
every $K\ge1$, we get
\begin{equation}\label{eq:Gphase_estimate}
\begin{aligned}
 &\dashint_{B_{\varrho_i/8}}
 \Bigl[|V_G(Dw_i)-V_G(Dv_i)|^2
 +a(x)|V_H(Dw_i)-V_H(Dv_i)|^2\Bigr]\,dx\\
 &\qquad\le C\left(
 \varrho_i^\eta+K^\alpha\varrho_i^{\alpha\gamma}
 +K_0K^{-\mu_G}\right)
 \dashint_{4B_i}\Psii(x,|Du|)\,dx,
\end{aligned}
\end{equation}
where $\eta:=\frac{\alpha\gamma s_1}{1+s(H)}$ and
$C\equiv C(\data,d)$ is independent of $K$ and $K_0$.
\end{lemma}

\begin{proof}
We may assume that $E_i>0$, since for $E_i=0$ both $w_i$ and $v_i$
are constant on $B_{\varrho_i/4}$.

By the H\"older continuity of $a$, we observe that
\begin{equation}\label{eq:G-phase-a-oscillation}
 0\le a(x)-a_i\le c\varrho_i^\alpha
 \qquad\text{for every }x\in 2B_i.
\end{equation}
Using the properties of $V_H$, we have
\begin{equation}\label{eq:4.3}
\begin{aligned}
 &a(x)|V_H(Dw_i)-V_H(Dv_i)|^2\\
 &\qquad\le a_i|V_H(Dw_i)-V_H(Dv_i)|^2\\
 &\quad \qquad+c(a(x)-a_i)
 \bigl[H(|Dw_i|)+H(|Dv_i|)\bigr].
\end{aligned}
\end{equation}
In view of \eqref{eq:finalcomparison-energy}, it remains to estimate the two
terms involving $a(x)-a_i$.

\medskip
\noindent\emph{Estimate for $Dw_i$.}
Scaling back in \eqref{eq:normalized-higher} and using
H\"older's inequality gives
\begin{equation}\label{eq:aux-energy}
\begin{aligned}
 \dashint_{B_{\varrho_i/4}}G(|Dw_i|)\,dx
 &\le
 \left(
 \dashint_{B_{\varrho_i/4}}[\Psii(x,|Dw_i|)]^{1+\delta_0}\,dx
 \right)^{\frac1{1+\delta_0}}\\
 &\le C\Psii_i^-(E_i).
\end{aligned}
\end{equation}
Moreover, by \eqref{eq:G-phase}, \eqref{eq:113}, and
\eqref{eq:71}, we have
\begin{equation}\label{eq:4.6}
\begin{aligned}
 \Psii_i^-(E_i)
 &=G(E_i)+a_iH(E_i)\\
 &\le
 \bigl[1+CK_0\varrho_i^\alpha(1+E_i^\alpha)\bigr]G(E_i)\\
 &\le CK_0G(E_i),
\end{aligned}
\end{equation}
where we used $\varrho_i\le1$ and $K_0\ge1$.

For $K\ge1$, define
\[
 \mathcal G_i:=\{x\in B_{\varrho_i/4}:|Dw_i(x)|\le KE_i\}
 \quad \text{ and }\quad
 \mathcal B_i:=B_{\varrho_i/4}\setminus\mathcal G_i.
\]

On $\mathcal G_i$, estimates \eqref{eq:G-phase-a-oscillation}
and \eqref{eq:113} give
\begin{align*}
 (a(x)-a_i)H(|Dw_i|)
 &\le C\varrho_i^\alpha(1+|Dw_i|^\alpha)G(|Dw_i|)\\
 &\le C\varrho_i^\alpha(1+K^\alpha E_i^\alpha)G(|Dw_i|)\\
 &\le CK^\alpha\varrho_i^{\alpha\gamma}G(|Dw_i|),
\end{align*}
where the last inequality follows from \eqref{eq:71}.
Using \eqref{eq:aux-energy}, we find
\[
 \dashint_{B_{\varrho_i/4}}
 \chi_{\mathcal G_i}(a(x)-a_i)H(|Dw_i|)\,dx
 \le CK^\alpha\varrho_i^{\alpha\gamma}\Psii_i^-(E_i).
\]

We next estimate the integral over $\mathcal B_i$.
By Chebyshev's inequality, \eqref{eq:aux-energy}, and
the lower growth bound \eqref{eq:index} for $G$, we get
\begin{align*}
 \frac{|\mathcal B_i|}{|B_{\varrho_i/4}|}
 &\le
 \frac{1}{G(KE_i)}
 \dashint_{B_{\varrho_i/4}}G(|Dw_i|)\,dx\\
 &\le
 \frac{C\Psii_i^-(E_i)}
 {K^{1+1/s(G)}G(E_i)}\\
 &\le CK_0K^{-(1+1/s(G))},
\end{align*}
where we used \eqref{eq:4.6} in the last step.
Since $(a(x)-a_i)H(|Dw_i|)\le\Psii(x,|Dw_i|)$,
H\"older's inequality and \eqref{eq:aux-energy} give
\begin{align*}
 &\dashint_{B_{\varrho_i/4}}
 \chi_{\mathcal B_i}(a(x)-a_i)H(|Dw_i|)\,dx\\
 &\qquad\le
 \left(\frac{|\mathcal B_i|}{|B_{\varrho_i/4}|}\right)^
 {\frac{\delta_0}{1+\delta_0}}
 \left(
 \dashint_{B_{\varrho_i/4}}[\Psii(x,|Dw_i|)]^{1+\delta_0}\,dx
 \right)^{\frac1{1+\delta_0}}\\
 &\qquad\le
 C K_0^{\frac{\delta_0}{1+\delta_0}}
 K^{-\mu_G}\Psii_i^-(E_i)\\
 &\qquad\le CK_0K^{-\mu_G}\Psii_i^-(E_i).
\end{align*}
Combining the estimates on $\mathcal G_i$ and $\mathcal B_i$
and recalling \eqref{E_and_u_est}, we conclude that
\begin{equation}\label{eq:coefferror}
\begin{aligned}
 &\dashint_{B_{\varrho_i/4}}(a(x)-a_i)H(|Dw_i|)\,dx\\
 &\qquad\le C\left(
 K^\alpha\varrho_i^{\alpha\gamma}+K_0K^{-\mu_G}\right)
 \dashint_{4B_i}\Psii(x,|Du|)\,dx.
\end{aligned}
\end{equation}

\medskip
\noindent\emph{Estimate for $Dv_i$.}
By the minimality of $\bar h_i$ and \eqref{eq:normalized-energy}, we can write
\[
 \dashint_{B_{1/8}}\bar{\Psii}_{0,i}(|D\bar h_i|)\,dy
 \le
 \dashint_{B_{1/8}}\bar{\Psii}_{0,i}(|D\bar w_i|)\,dy
 \le C.
\]
Applying the Lipschitz estimate from
\cite[Lemmas~5.1 and 5.2]{Lieberman1991}
(see also \cite[(7.101)]{Baasandorj_2025}) gives
\[
 \sup_{B_{1/16}}\bar{\Psii}_{0,i}(|D\bar h_i|)
 \le c\dashint_{B_{1/8}}\bar{\Psii}_{0,i}(|D\bar h_i|)\,dy
 \le C.
\]
Since $\bar{\Psii}_{0,i}(1)=1$, the lower growth bound yields
\[
 \bar{\Psii}_{0,i}(t)\ge t^{1+1/s_0}
 \qquad\text{for }t\ge1.
\]
Consequently,
\[
 \|D\bar h_i\|_{L^\infty(B_{1/16})}\le c.
\]
Scaling back, we have
\begin{equation}\label{lipsch_v_i}
 \|Dv_i\|_{L^\infty(B_{\varrho_i/8})}\le cE_i,
 \qquad
 \sup_{B_{\varrho_i/8}}\Psii_i^-(|Dv_i|)
 \le c\Psii_i^-(E_i).
\end{equation}
Using \eqref{eq:G-phase-a-oscillation}, \eqref{eq:113},
\eqref{eq:71}, and \eqref{lipsch_v_i}, we find
\begin{align*}
 (a(x)-a_i)H(|Dv_i|)
 &\le C\varrho_i^\alpha(1+|Dv_i|^\alpha)G(|Dv_i|)\\
 &\le C\varrho_i^{\alpha\gamma}G(|Dv_i|)
 \qquad\text{in }B_{\varrho_i/8}.
\end{align*}
Thus, by \eqref{lipsch_v_i} and \eqref{E_and_u_est}, we have
\begin{equation}\label{eq:coefferror_2}
\begin{aligned}
 \dashint_{B_{\varrho_i/8}}(a(x)-a_i)H(|Dv_i|)\,dx
 &\le C\varrho_i^{\alpha\gamma}\Psii_i^-(E_i)\\
 &\le C\varrho_i^{\alpha\gamma}
 \dashint_{4B_i}\Psii(x,|Du|)\,dx.
\end{aligned}
\end{equation}

Finally, combining \eqref{eq:finalcomparison-energy}, \eqref{eq:4.3},
\eqref{eq:coefferror}, and \eqref{eq:coefferror_2}, and using $K\ge1$ and
$|B_{\varrho_i/4}|/|B_{\varrho_i/8}|=2^n$, we obtain
\eqref{eq:Gphase_estimate}.
\end{proof}

We next consider the $(G,H)$-phase, where the comparability
of $a(x)$ and $a_i$ allows us to control the approximation
error in terms of $K_0$.

\begin{lemma}[Estimates in the $(G,H)$-phase]\label{lem:GHphase}
There exists $K_*\equiv K_*(\data)\ge4$ such that, whenever
\eqref{eq:GH-phase} holds with $K_0\ge K_*$ and $R_i\le R_*$,
we have
\begin{equation}\label{eq:finalcomparison_GH}
\begin{aligned}
 &\dashint_{B_{\varrho_i/8}}
 \Bigl[|V_G(Dw_i)-V_G(Dv_i)|^2
 +a(x)|V_H(Dw_i)-V_H(Dv_i)|^2\Bigr]\,dx\\
 &\qquad\le
 cK_0^{-\frac{s_1}{1+s(H)}}
 \dashint_{4B_i}\Psii(x,|Du|)\,dx,
\end{aligned}
\end{equation}
where $c\equiv c(\data)$ is independent of $K_0$.
\end{lemma}

\begin{proof}
We may assume that $E_i>0$. By the H\"older continuity of $a$
and \eqref{eq:GH-phase}, we get
\[
 0\le a(x)-a_i
 \le 4^\alpha[a]_{0,\alpha}\varrho_i^\alpha
 \le \frac{4a_i}{K_0}
 \qquad\text{for every }x\in2B_i.
\]
Since $K_0\ge4$, it follows that
\begin{equation}\label{eq:comparable}
 a_i\le a(x)\le2a_i
 \qquad\text{for every }x\in2B_i.
\end{equation}

By the definitions of $\bar a_i$ and $\bar a_i^0$,
\[
 0\le\bar a_i(y)-\bar a_i^0
 \le\frac{4}{K_0}\bar a_i^0
 \qquad\text{for every }y\in B_{1/8}.
\]
Since $\bar{\Psii}_{0,i}(1)=\bar H_i(1)=1$, we have
$\bar a_i^0\le1$. Hence
\[
 I_i=\|\bar a_i-\bar a_i^0\|_{L^\infty(B_{1/8})}
 \le\frac4{K_0}\le1.
\]
Using \eqref{eq:testing} and \eqref{eq:closeness}, we find
\begin{equation}\label{eq:GH-residual}
 \left|\dashint_{B_{1/8}}
 \langle\bar A_{0,i}(D\bar w_i),D\varphi\rangle\,dy\right|
 \le cK_0^{-\frac1{1+s(H)}}
 \|D\varphi\|_{L^\infty(B_{1/8})}
\end{equation}
for every $\varphi\in C_c^\infty(B_{1/8})$.

We choose $K_*$ sufficiently large so that
\[
 cK_*^{-\frac1{1+s(H)}}<1.
\]
The estimates \eqref{eq:normalized-energy},
\eqref{eq:normalized-higher}, and \eqref{eq:GH-residual} allow us to apply \cite[Lemma~6.1]{Baasandorj_2025} to
$\bar w_i$ with the operator $\bar A_{0,i}$.
By uniqueness of the minimizer, we have
\begin{align*}
 &\dashint_{B_{1/8}}
 \Bigl[
 |V_{\bar G_i}(D\bar w_i)-V_{\bar G_i}(D\bar h_i)|^2\\
 &\qquad\qquad
 +\bar a_i^0
 |V_{\bar H_i}(D\bar w_i)-V_{\bar H_i}(D\bar h_i)|^2
 \Bigr]\,dy\\
 &\qquad\le cK_0^{-\frac{s_1}{1+s(H)}}.
\end{align*}

Scaling back as in the proof of Lemma~\ref{lem:frozen}
and using \eqref{E_and_u_est}, we get
\begin{equation}\label{eq:frozenGH}
\begin{aligned}
 &\dashint_{B_{\varrho_i/4}}
 \Bigl[|V_G(Dw_i)-V_G(Dv_i)|^2
 +a_i|V_H(Dw_i)-V_H(Dv_i)|^2\Bigr]\,dx\\
 &\qquad\le
 cK_0^{-\frac{s_1}{1+s(H)}}\Psii_i^-(E_i)\\
 &\qquad\le
 cK_0^{-\frac{s_1}{1+s(H)}}
 \dashint_{4B_i}\Psii(x,|Du|)\,dx.
\end{aligned}
\end{equation}

Finally, using \eqref{eq:comparable} and
$|B_{\varrho_i/4}|/|B_{\varrho_i/8}|=2^n$,
we conclude \eqref{eq:finalcomparison_GH}.
\end{proof}

\subsection{Matching the two phases and Lipschitz estimates}
We can now combine the estimates from Lemmas~\ref{lem:Gphase} and \ref{lem:GHphase} to prove the following lemma.
\begin{lemma}\label{thm:unified}
Let $B_i$ be a ball selected in the covering argument with
$R_i\le R_*$. Then, for every $K\ge1$ and $K_0\ge K_*$, we get
\begin{equation}\label{eq:matched}
\begin{aligned}
 &\dashint_{B_{\varrho_i/8}}
 \Bigl[|V_G(Dw_i)-V_G(Dv_i)|^2
 +a(x)|V_H(Dw_i)-V_H(Dv_i)|^2\Bigr]\,dx\\
 &\qquad\le
 \left[
 c_1K_0^{-\frac{s_1}{1+s(H)}}
 +c_0\left(\varrho_i^\eta
 +K^\alpha\varrho_i^{\alpha\gamma}
 +K_0K^{-\mu_G}\right)
 \right]
 \dashint_{4B_i}\Psii(x,|Du|)\,dx,
\end{aligned}
\end{equation}
where $c_0\equiv c_0(\data,d)$ and $c_1\equiv c_1(\data)$
are independent of $K$ and $K_0$.
\end{lemma}

\begin{proof}
The estimate follows from \eqref{eq:finalcomparison_GH}
in the $(G,H)$-phase and from \eqref{eq:Gphase_estimate}
in the $G$-phase.
\end{proof}

Combining Lemmas~\ref{lem:data} and \ref{thm:unified}, using the inequality
\[
 |V_\Phi(Du)-V_\Phi(Dv_i)|^2
 \le 2|V_\Phi(Du)-V_\Phi(Dw_i)|^2
 +2|V_\Phi(Dw_i)-V_\Phi(Dv_i)|^2
\]
 for $\Phi\in\{G,H\}$, and recalling that $\varrho_i\le r$ and $T(4B_i)\le\lambda$, we obtain
\begin{equation}\label{eq:Slambda}
\begin{aligned}
 &\dashint_{B_{\varrho_i/8}}
 \Bigl[|V_G(Du)-V_G(Dv_i)|^2
 +a(x)|V_H(Du)-V_H(Dv_i)|^2\Bigr]\,dx\\
 &\qquad\le S(\varepsilon,r,K,K_0,M)\lambda,
\end{aligned}
\end{equation}
where
\begin{equation}\label{eq:Sdef}
\begin{aligned}
 S(\varepsilon,r,K,K_0,M)
 :={}&
 2\varepsilon+\frac{2c_\varepsilon}{M}
 +2c_1K_0^{-\frac{s_1}{1+s(H)}}\\
 &+2c_0\left(r^\eta
 +K^\alpha r^{\alpha\gamma}
 +K_0K^{-\mu_G}\right).
\end{aligned}
\end{equation}
We conclude this section by proving an interior Lipschitz estimate for $v_i$.

\begin{lemma}[Lipschitz estimate for $v_i$]\label{lem:vilipschitz}
Let $B_i$ be a ball selected in the covering argument with
$R_i\le R_*$, and let $v_i$ be the minimizer of
\eqref{second_comp}. Then
\begin{equation}\label{eq:vilipsup-final}
 \sup_{B_{\varrho_i/8}}\Psii(x,|Dv_i|)
 \le c_l\dashint_{4B_i}\Psii(x,|Du|)\,dx
 \le c_l\lambda,
\end{equation}
where $c_l\equiv c_l(\data,d)\ge1$ is independent of
$K$, $K_0$, $\varepsilon$, $M$, and $r$.
\end{lemma}

\begin{proof}
The estimates \eqref{lipsch_v_i} in the $G$-phase and
\eqref{eq:comparable} in the $(G,H)$-phase give
\[
\Psii(x,|Dv_i|)\le c\Psii_i^-(|Dv_i|)
\qquad\text{in }B_{\varrho_i/8},
\]
where $c\equiv c(\data,d)$ is independent of $K$ and $K_0$.
Applying \cite[Lemmas~5.1 and 5.2]{Lieberman1991} and using the
minimality of $v_i$ and $w_i$, we find
\begin{align*}
\sup_{B_{\varrho_i/8}}\Psii(x,|Dv_i|)
&\le c\sup_{B_{\varrho_i/8}}\Psii_i^-(|Dv_i|)\\
&\le c\dashint_{B_{\varrho_i/4}}\Psii_i^-(|Dv_i|)\,dx\\
&\le c\dashint_{B_{\varrho_i/4}}\Psii_i^-(|Dw_i|)\,dx\\
&\le c\dashint_{4B_i}\Psii(x,|Dw_i|)\,dx\\
&\le c_l\dashint_{4B_i}\Psii(x,|Du|)\,dx
\le c_l\lambda,
\end{align*}
where the last inequality follows from \eqref{eq:exitID}.
\end{proof}

\section{Proof of Theorem~\ref{thm:main}}\label{Sec_main}
By the covering argument in the preceding section, there exists a countable family of disjoint balls $\{\tilde B_i\}=\{B_{\rho_{y_i}}(y_i)\}$ satisfying \eqref{ball_def_1} and \eqref{ball_def_2}.

Following \cite[Step~9]{Baasandorj2020}, we establish the
following level-set inequality.

\begin{proposition}[Level-set inequality]\label{prop:levelset}
Let $\lambda>\lambda_0$ with $\la_0$ as in \eqref{exit_2}, and let $\tilde B_i$ be a ball
selected in the covering argument satisfying $R_i\le R_*$.
With $B_{\varrho_i/8}=5\tilde B_i$ and $c_l$ as in
\eqref{eq:vilipsup-final}, we have
\begin{align*}
&\int_{B_{\varrho_i/8}\cap\{\Psi(x,|Du|)>4(s(G)+s(H)) c_l\lambda\}}\Psi(x,|Du|)\,dx\\
&\quad\le8\cdot5^n\,S(\ve,r,K,K_0,M)\int_{\tilde B_i\cap\{\Psi(x,|Du|)>\lambda/4\}}\Psi(x,|Du|)\,dx\\
&\qquad+8\cdot5^n\,S(\ve,r,K,K_0,M)\int_{\tilde B_i\cap\{\Psi(x,|F|)>\lambda/(4M)\}}M\Psi(x,|F|)\,dx .
\end{align*}
\end{proposition}
\begin{proof}
Set $U:=B_{\varrho_i/8}\cap\{\Psi(x,|Du|)>4(s(G)+s(H)) c_l\lambda\}$.
On $U$ we have $2(s(G)+s(H)) c_l\lambda\le\frac12\Psi(x,|Du|)$, hence
\begin{align*}
&2(s(G)+s(H)) c_l\lambda|U|+\tfrac12\int_U\Psi(x,|Du|)\,dx\le\int_U\Psi(x,|Du|)\,dx\\
&\quad\le\frac{2(s(G)+s(H))}{1+(s(G)+s(H))}\int_{B_{\varrho_i/8}}\big[|V_G(Du)-V_G(Dv_i)|^2\\
&\quad\qquad+a(x)|V_H(Du)-V_H(Dv_i)|^2\big]\,dx+2(s(G)+s(H))\int_U\Psi(x,|Dv_i|)\,dx\\
&\quad\le\frac{2(s(G)+s(H))}{1+(s(G)+s(H))}\int_{B_{\varrho_i/8}}\big[|V_G(Du)-V_G(Dv_i)|^2\\
&\quad\qquad+a(x)|V_H(Du)-V_H(Dv_i)|^2\big]\,dx+2(s(G)+s(H)) c_l\lambda|U| .
\end{align*}
Since
$2(s(G)+s(H))/(1+(s(G)+s(H)))\le2$, we obtain
\begin{align*}
\int_U\Psi(x,|Du|)\,dx&\le4|B_{\varrho_i/8}|\dashint_{B_{\varrho_i/8}}\big[|V_G(Du)-V_G(Dv_i)|^2\\
&\qquad\qquad+a(x)|V_H(Du)-V_H(Dv_i)|^2\big]\,dx\\
&\overset{\eqref{eq:Slambda}}{\le}4\cdot5^n\,S(\ve,r,K,K_0,M)\,\lambda\,|\tilde B_i|, 
\end{align*}
because $|B_{\varrho_i/8}|=|5\tilde B_i|=5^n|\tilde B_i|$. It remains to estimate $|\tilde B_i|$ uniformly. From \eqref{eq:exitID}, we have  
$$\lambda|\tilde B_i|=\int_{\tilde B_i}[\Psi(x,|Du|)+M\Psi(x,|F|)]\,dx.$$
Splitting the two integrands at the levels $\lambda/4$ and $\lambda/(4M)$, respectively, we obtain
\begin{align*}
|\tilde B_i|&\le\frac2\lambda\int_{\tilde B_i\cap\{\Psi(x,|Du|)>\lambda/4\}}\Psi(x,|Du|)\,dx\\
&\qquad+\frac2\lambda\int_{\tilde B_i\cap\{\Psi(x,|F|)>\lambda/(4M)\}}M\Psi(x,|F|)\,dx,
\end{align*}
so that $\lambda|\tilde B_i|$ is at most twice the sum of the two integrals. Inserting this into
the estimate for $\int_U\Psi(x,|Du|)\,dx$ gives the claim.
\end{proof}

We set
\[
c_2:=16(s(G)+s(H))c_l
\]
and sum the estimate in Proposition~\ref{prop:levelset} over the disjoint family of balls $\{\tilde B_i\}$ defined in
Section~\ref{sec_comparison}. The balls $B_{\varrho_i/8}=5\tilde B_i$ cover $E_{\lambda}^{r_1}$ up to a null set, and $E_{\lambda}^{r_1}$ contains
$E_{c_2\lambda/4}^{r_1}$. Writing $4\lambda/c_2$ in place of $\lambda$, for every
$\lambda>\lambda_1:=4(s(G)+s(H)) c_l\lambda_0$, we obtain
\begin{equation}\label{eq:goodlambda}
\begin{aligned}
\int_{E_\lambda^{r_1}}\Psi(x,|Du|)\,dx
&\le8\cdot5^n\,S(\ve,r,K,K_0,M)\int_{E_{\lambda/c_2}^{r_2}}\Psi(x,|Du|)\,dx\\
&\quad+8\cdot5^n\,S(\ve,r,K,K_0,M)\int_{\mathcal F_{\lambda/(c_2M)}^{r_2}}M\Psi(x,|F|)\,dx,
\end{aligned}
\end{equation}
where $\mathcal F_\lambda^s:=\{x\in B_s(x_0):\Psi(x,|F|)>\lambda\}$.

We now turn to the proof of Theorem~\ref{thm:main}.

\begin{proof}[Proof of Theorem~\ref{thm:main}]
We proceed as in \cite[Step~10]{Baasandorj2020}. For $t>0$, we define the truncated function
$$[\Psi(x,|Du|)]_t:=\min\{\Psi(x,|Du|),t\}.$$
Let $t>\lambda_1=4(s(G)+s(H)) c_l\lambda_0$ and multiply
\eqref{eq:goodlambda} by $\Upsilon''(\lambda)\ge0$. Integrating over $\lambda\in[\lambda_1,t]$, we get
\begin{equation}\label{eq:intgl}
\int_{\lambda_1}^t\Upsilon''(\lambda)\int_{E_\lambda^{r_1}}\Psi(x,|Du|)\,dx\,d\lambda\le8\cdot5^nS(\ve,r,K,K_0,M)\,(\mathrm I_1+\mathrm I_2),
\end{equation}
where
\begin{align*}
\mathrm I_1&:=\int_{\lambda_1}^t\Upsilon''(\lambda)\int_{E^{r_2}_{\lambda/c_2}}\Psi(x,|Du|)\,dx\,d\lambda,\\
\mathrm I_2&:=\int_{\lambda_1}^t\Upsilon''(\lambda)\int_{\mathcal F^{r_2}_{\lambda/(c_2M)}}M\Psi(x,|F|)\,dx\,d\lambda .
\end{align*}
By Fubini's theorem, the left-hand side of \eqref{eq:intgl} is bounded from below by
\[
\int_{B_{r_1}}\Upsilon'([\Psi(x,|Du|)]_t)\Psi(x,|Du|)\,dx
-\Upsilon'(\lambda_1)\int_{B_{r_1}}\Psi(x,|Du|)\,dx .
\]
To estimate $\mathrm I_1$ and $\mathrm I_2$, we use that \eqref{eq:Phi-structure} gives
$\Upsilon'(\theta\tau)\le\theta^{s(\Upsilon)}\Upsilon'(\tau)$ for $\theta\ge1$ and $\tau\ge0$.
Since $[c_2\Psi(x,|Du|)]_t\le c_2[\Psi(x,|Du|)]_t$, Fubini's theorem yields
\begin{align*}
\mathrm I_1&\le\int_{B_{r_2}}\Upsilon'([c_2\Psi(x,|Du|)]_t)\Psi(x,|Du|)\,dx\\
&\le c_2^{s(\Upsilon)}\int_{B_{r_2}}\Upsilon'([\Psi(x,|Du|)]_t)\Psi(x,|Du|)\,dx
\end{align*}
and
\begin{align*}
\mathrm I_2&\le\int_{B_{r_2}}\Upsilon'(c_2M\Psi(x,|F|))\,M\Psi(x,|F|)\,dx\\
&\le(1+s(\Upsilon))\,c_2^{s(\Upsilon)}M^{s(\Upsilon)+1}\int_{B_{r_2}}\Upsilon(\Psi(x,|F|))\,dx .
\end{align*}
Moreover, \eqref{exit_2} implies $\int_{B_{r_1}}\Psi(x,|Du|)\,dx\le\lambda_0|B_{r_2}|$, and hence
\begin{equation}\label{eq:lower-level}
\begin{aligned}
\Upsilon'(\lambda_1)\int_{B_{r_1}}\Psi(x,|Du|)\,dx
&\le\bigl(4(s(G)+s(H))c_l\bigr)^{s(\Upsilon)}\Upsilon'(\lambda_0)\lambda_0|B_{r_2}|\\
&\le c_m|B_{r_2}|\Upsilon(\lambda_0)
\end{aligned}
\end{equation}
with $c_m:=(1+s(\Upsilon))\bigl(4(s(G)+s(H))c_l\bigr)^{s(\Upsilon)}$. Inserting these estimates
into \eqref{eq:intgl}, we obtain
\begin{equation}\label{eq:step10}
\begin{aligned}
&\int_{B_{r_1}}\Upsilon'([\Psi(x,|Du|)]_t)\Psi(x,|Du|)\,dx\\
&\qquad\le A\,S\int_{B_{r_2}}\Upsilon'([\Psi(x,|Du|)]_t)\Psi(x,|Du|)\,dx\\
&\qquad\quad+A\,S\,M^{s(\Upsilon)+1}\int_{B_{r_2}}\Upsilon(\Psi(x,|F|))\,dx+c_m|B_{r_2}|\Upsilon(\lambda_0),
\end{aligned}
\end{equation}
where $A:=c_f c_l^{s(\Upsilon)}$ with $c_f\equiv c_f(n,s(G),s(H),s(\Upsilon))\ge1$. Both $A$ and $c_m$ depend only on $\data$, $d$, and $s(\Upsilon)$ and are independent of $t$, $\ve$, $K$, $K_0$, $M$, and $r$.

For $0<t\le\lambda_1$, \eqref{eq:step10} follows from $\Upsilon'([\Psi(x,|Du|)]_t)\le\Upsilon'(\lambda_1)$ and \eqref{eq:lower-level}.
Hence \eqref{eq:step10} holds for every $t>0$.

We now choose $K_0$, $K$, $\ve$, $M$, and $r$ so that
\begin{equation}\label{eq:AS-half}
A\,S(\ve,r,K,K_0,M)\le\frac12,
\end{equation}
where $S$ has been defined in \eqref{eq:Sdef} and $A$ is the constant of \eqref{eq:step10}. We may assume that $c_0,c_1,c_\ve\ge1$. Recall also that $c_l\ge1$, so $A\ge1$. First we choose
$K_0\equiv K_0(\data,d,s(\Upsilon))$ and then $K\equiv K(\data,d,s(\Upsilon))\ge1$ as follows
\begin{equation}\label{eq:K0-explicit}
K_0:=\max\Big\{K_*,\ \big(24Ac_1\big)^{\frac{1+s(H)}{s_1}}\Big\}
\qquad\text{and}\qquad
K:=\big(24Ac_0K_0\big)^{1/\mu_G},
\end{equation}
where $K_*$ is the constant in Lemma~\ref{lem:GHphase}, and $c_0$, $c_1$, and $c_l$ do not depend on
$K$, $K_0$, $\ve$, $M$, or $r$. Next, we set $\ve\equiv\ve(\data,d,s(\Upsilon))\in(0,1)$ as
\begin{equation}\label{eq:eps-explicit}
\ve:=\frac1{24A}.
\end{equation}
So $c_\ve$ in \eqref{eq:Sdef} depends only on $\data$, $d$, and $s(\Upsilon)$. We therefore choose
\begin{equation}\label{eq:M-explicit}
M:=24A\,c_\ve\ (\ge1),
\end{equation}
which is in turn a constant depending only on $\data$, $d$, and $s(\Upsilon)$. Finally, we select
$r\equiv r(\data,d,s(\Upsilon))$ so small that
\begin{equation}\label{eq:r-explicit}
r\le\min\Big\{4R_*,\ \big(24Ac_0\big)^{-1/\eta},\ \big(24Ac_0K^\alpha\big)^{-1/(\alpha\gamma)}\Big\},
\end{equation}
where $R_*$ is the radius in Lemma~\ref{lem:frozen} and $\eta=\frac{\alpha\gamma s_1}{1+s(H)}$
in \eqref{eq:Gphase_estimate} (in particular $r\le1$). All the above choices of constants as in
\eqref{eq:K0-explicit}--\eqref{eq:r-explicit} ensure that \eqref{eq:AS-half} holds.

It remains to absorb the first term on the right-hand side of \eqref{eq:step10}. For $t>0$ and $R/2\le s\le R$, set
\[
\phi_t(s):=\int_{B_s}\Upsilon'([\Psi(x,|Du|)]_t)\Psi(x,|Du|)\,dx .
\]
This quantity is bounded by $\Upsilon'(t)\int_{B_R}\Psi(x,|Du|)\,dx<\infty$. The definition of
$\lambda_0$ in \eqref{exit_2} gives
\[
\lambda_0\le\left(\frac{160R}{r_2-r_1}\right)^n\dashint_{B_R}\big[\Psi(x,|Du|)+M\Psi(x,|F|)\big]\,dx .
\]
Using \eqref{eq:index} for $\Upsilon$, \eqref{eq:step10}, and \eqref{eq:AS-half}, we therefore find
\begin{align*}
\phi_t(r_1)&\le\frac12\phi_t(r_2)+c\int_{B_R}\Upsilon(\Psi(x,|F|))\,dx\\
&\quad+c\left(\frac{R}{r_2-r_1}\right)^{n(1+s(\Upsilon))}|B_R|\,
\Upsilon\left(\dashint_{B_R}\big[\Psi(x,|Du|)+M\Psi(x,|F|)\big]\,dx\right)
\end{align*}
for all $R/2\le r_1<r_2\le R$, where $c\equiv c(\data,d,s(\Upsilon))$ is independent of $t$, $r_1$, and $r_2$.
By the iteration lemma in \cite[Lemma~6.1]{2003_Giusti_Direct_methods_in_the_calculus_of_variations}, it follows that
\begin{align*}
\phi_t(R/2)&\le c\,|B_R|\,\Upsilon\left(\dashint_{B_R}\big[\Psi(x,|Du|)+M\Psi(x,|F|)\big]\,dx\right)\\
&\quad+c\int_{B_R}\Upsilon(\Psi(x,|F|))\,dx .
\end{align*}
We let $t\to\infty$ and use $\Upsilon(\tau)\le\Upsilon'(\tau)\tau$ on the left-hand side. On the
right-hand side, \eqref{eq:index} and Jensen's inequality give
\begin{align*}
&\Upsilon\left(\dashint_{B_R}\big[\Psi(x,|Du|)+M\Psi(x,|F|)\big]\,dx\right)\\
&\qquad\le c\,\Upsilon\left(\dashint_{B_R}\Psi(x,|Du|)\,dx\right)+c\dashint_{B_R}\Upsilon(\Psi(x,|F|))\,dx .
\end{align*}
This proves \eqref{eq:cz-bounded-local}. Since every compact subset of $\Om$ can be covered by
finitely many balls $B_{R/2}$ with $B_R\subset\Om_0$ and $R\le r$ for a suitable $\Om_0\Subset\Om$,
\eqref{eq:cz-bounded-transfer} follows.
\end{proof}

\end{document}